\documentclass[final,hidelinks,oneeqnum,onefignum,onetabnum,onealgnum,onethmnum]{siamart251216}
\ifdefined\pdfminorversion\pdfminorversion=7\fi

\usepackage[english]{babel}
\usepackage{amsfonts}
\usepackage{graphicx}
\usepackage{tabularray}
\usepackage{array}
\usepackage{amssymb}
\usepackage{microtype}
\usepackage{algpseudocode}
\usepackage[section]{placeins}

\theoremstyle{plain}
\theoremheaderfont{\normalfont\scshape}
\theorembodyfont{\normalfont\itshape}
\newtheorem{prop}{Proposition}

\renewtheorem{lemma}{Lemma}

\renewtheorem{definition}{Definition}
\newtheorem{assumption}{Assumption}
\theoremheaderfont{\normalfont\itshape}
\theorembodyfont{\normalfont}
\newtheorem{remark}{Remark}

\title{Matrix Factorisation Techniques for Path Signatures}
\author{Daniil Shmelev\thanks{Department of Mathematics, Imperial College London (\texttt{daniil.shmelev23@imperial.ac.uk}, \texttt{c.salvi@imperial.ac.uk}).} \and Cristopher Salvi\footnotemark[1]}
\headers{Matrix Factorisation Techniques for Path Signatures}{D. Shmelev and C. Salvi}

\begin{document}
\maketitle

\begin{abstract}
Path signature transforms have become an increasingly popular tool in the analysis of sequential data. Efficient computation is essential for their use in practical applications. We propose algorithms based on matrix multiplication for the computation of truncated signatures and individual signature coefficients. For a path with $n$ linear segments in fixed dimension $d\geq2$, the forward and backward passes for its depth-$m$ truncated signature each use $\mathcal{O}_d(nd^{(\omega-1)m/2})$ arithmetic operations when $m\geq2$ and $n\geq d^{m/2}$, assuming that $q \times q$ matrices can be multiplied in $\mathcal{O}(q^\omega)$ operations for some $2<\omega<3$. The algorithm achieves an asymptotic speedup as $m\to\infty$ over Horner's algorithm, which requires $\mathcal{O}(nd^m)$ operations. For a single level-$m$ coefficient, our proposed algorithm uses $\tfrac12 nm^2+\mathcal{O}(nm)$ multiplications, compared to $nm^2+\mathcal{O}(nm)$ for Horner's recurrence. We derive backpropagation algorithms for our methods and compare their performance with Horner's algorithm on CPU and GPU.
\end{abstract}

\section{Introduction}

Sequential data are often represented as continuous paths, obtained by interpolating discrete observations in time. The signature transform provides a collection of features for such paths, encoding their ordered interactions through iterated integrals. First introduced by Chen~\cite{chen1954iterated}, the signature of a continuous path $X:[0,T]\to\mathbb{R}^d$ of bounded variation is given by the sequence of tensors
\begin{equation}
    S(X):=(1,S^1(X),S^2(X),\ldots), \qquad S^k(X):=\int_{0<t_1<\cdots<t_k<T} dX_{t_1}\otimes\cdots\otimes dX_{t_k}.
\end{equation}

On compact sets of bounded-variation paths where signature coordinates are continuous and separate points, the Stone-Weierstrass theorem implies that linear functionals of signatures are dense in the continuous, real-valued functions. This universal approximation property provides a mathematical basis for using truncated signatures as features in models of sequential data~\cite{chevyrev2016primer}. Signatures can also be applied to learned transformations of a path, as in deep signature models~\cite{bonnier2019deep}. In this setting, training requires efficient differentiation through the signature computation.\par\medskip

In practice, the underlying path $X$ is usually a piecewise linear interpolation of discrete data. If $X$ is formed of $n$ linear increments $v_1,\ldots,v_n\in\mathbb{R}^d$, Chen's identity gives
\begin{equation}
    S(X)=\exp(v_1)\otimes\cdots\otimes\exp(v_n), \qquad \exp(v)=\sum_{k=0}^{\infty}\frac{v^{\otimes k}}{k!}.
\end{equation}
Standard implementations of truncated signatures compute this product sequentially. Horner's method for polynomial evaluation can be used to rearrange the operations to reduce the number of multiplications. Write $S_i^k$ for level $k$ of the signature of the path formed by the first $i$ increments. For $k\geq2$, the update by increment $v_i$ can be written as~\cite{kidger2021signatory}
\begin{equation}\label{eq:horner_update}
    \begin{aligned}
        S_i^k &= \sum_{j=0}^{k} S_{i-1}^j\otimes\frac{v_i^{\otimes(k-j)}}{(k-j)!} \\
        &= \left(\cdots\left(\frac{v_i}{k}+S_{i-1}^1\right)\otimes\frac{v_i}{k-1}+\cdots+S_{i-1}^{k-1}\right)\otimes v_i+S_{i-1}^k.
    \end{aligned}
\end{equation}
The resulting algorithm requires $\mathcal{O}(nd^m)$ arithmetic operations and underlies the efficient implementations in computational libraries such as \texttt{pySigLib}~\cite{shmelev2025pysiglib} and \texttt{Signatory}~\cite{kidger2021signatory}.\par\medskip

Linear models on signature features often use sparsity-inducing regularisation, so that only a small subset of coefficients of the truncated signature tensor remains after feature selection~\cite{gyurko2013extracting, guo2025consistency}. This motivates computing selected signature coordinates without materialising the full truncated tensor. Horner's algorithm can be adapted to compute individual coefficients indexed by a word $I=(i_1,\ldots,i_m)$. Write $I_j=(i_1,\ldots,i_j)$ for the prefixes of this word. For each $j=1,\ldots,m$, the corresponding coefficient update is
\begin{equation}\label{eq:horner_coef}
    h_0^{(j)}:=1, \qquad h_r^{(j)}:=S_{i-1}^{I_r}+\frac{(v_i)_{i_r}}{j-r+1}h_{r-1}^{(j)}\quad(1\leq r<j), \qquad S_i^{I_j}=S_{i-1}^{I_j}+(v_i)_{i_j}h_{j-1}^{(j)}.
\end{equation}
In this paper, we propose the \emph{prefix-suffix} algorithm for the computation of dense truncated signatures as well as individual signature coefficients. The algorithm is based on a factorisation of the signature into a matrix product consisting of smaller signature terms of prefixes and suffixes of the underlying path. This factorisation can allow for a more efficient computation than Horner's algorithm when the workload is moderately high. We provide backpropagation algorithms for our method and compare them with the optimised Horner implementation in \texttt{pySigLib}~\cite{shmelev2025pysiglib}. Table~\ref{tab:complexity_comparison} summarises the theoretical arithmetic and memory costs.

\begin{table}[H]
    \centering
    \small
    \begin{tblr}{
        colspec={ccccc}, cells={valign=m}, colsep=4pt, rowsep=3pt,
        hlines={0.3pt,gray!45}, vlines={0.3pt,gray!45},
        hline{1,2,4,8}={0.6pt,gray!65}, vline{1,6}={0.6pt,gray!65},
        hline{6}={0.4pt,gray!55},
        row{1}={font=\bfseries,ht=8mm},
        row{2-3}={ht=10mm}, row{4-7}={ht=7mm}
    }
        Output & Pass & Algorithm & {Arithmetic\\complexity} & {Memory\\complexity} \\
        \SetCell[r=2]{c} \shortstack{Truncated\\Signature} & \SetCell[r=2]{c} \shortstack{Forward\\\& Backward} & Horner & $\mathcal{O}(nd^m)$ & $\mathcal{O}(d^m)$ \\
        & & Prefix-suffix & $\mathcal{O}_d(nd^{(\omega-1)m/2})^\dagger$ & $\mathcal{O}_d(nd^{m/2})$ \\
        \SetCell[r=4]{c} \shortstack{Signature\\Coefficient} & \SetCell[r=2]{c} Forward & Horner & $nm^2+\mathcal{O}(nm)$\textsuperscript{*} & $\mathcal{O}(m)$ \\
        & & Prefix-suffix & $\tfrac{1}{2}nm^2+\mathcal{O}(nm)$\textsuperscript{*} & $\mathcal{O}(nm)$ \\
        & \SetCell[r=2]{c} Backward & Horner & $\tfrac{7}{2}nm^2+\mathcal{O}(nm)$\textsuperscript{*} & $\mathcal{O}(m)$ \\
        & & Prefix-suffix & $\tfrac{5}{4}nm^2+\mathcal{O}(nm)$\textsuperscript{*} & $\mathcal{O}(nm^2)$ \\
    \end{tblr}
    \par\vspace{4pt}
    \caption{Arithmetic and memory complexities for truncated signatures and individual coefficients. Memory excludes inputs and outputs. Backward counts exclude the forward pass. *Number of multiplications. $^\dagger$Assumes fixed $d\geq2$, $m\geq2$, $n\geq d^{m/2}$ and the matrix multiplication assumptions of Theorem~\ref{thm:legendre_complexity}.}
    \label{tab:complexity_comparison}
\end{table}

Section~\ref{sec:full_signatures} develops the prefix-suffix factorisation for truncated signatures, its reformulation in the basis of shifted Legendre polynomials, and the resulting forward and backward algorithms. Section~\ref{sec:word_coefficients} applies the factorisation to individual coefficients and gives multiplication counts for both forward and backward algorithms. Section~\ref{sec:runtime_results} compares the algorithms with Horner's method on CPU and GPU.

\section{Truncated signatures via prefix-suffix factorisation}\label{sec:full_signatures}

Throughout, let $X$ be a piecewise linear path in $\mathbb{R}^d$ with vertices at $t_0 < \cdots < t_n$. Let $v_1, \ldots, v_n$ denote the increments of this path, with $v_i := X_{t_i} - X_{t_{i-1}}$. Write 
\begin{equation}
	S = (S^0, S^1, S^2, \ldots) \in \prod_{k=0}^\infty \left(\mathbb{R}^d\right)^{\otimes k}
\end{equation}
to denote the signature of $X$ and define the prefixes $P$ and suffixes $Q$ of the signature across $[t_0,t_n]$ by
\begin{equation}
    P_i := S_{t_0, t_i}, \qquad Q_i := S_{t_i, t_n}.
\end{equation}
We will write $S^{\leq m} = (S^0, \ldots, S^m)$ to denote the depth-$m$ truncated signature, and write $P^{\leq m} := (P^0, \ldots, P^m)$, $Q^{\leq m} := (Q^0, \ldots, Q^m)$.

\begin{definition}[Tensor flattening]\label{def:tensor_flattening}
    Let $e_1, \ldots, e_d$ be the standard basis of $\mathbb{R}^d$. For $a\geq0$ and a multi-index $I = (i_1, \ldots, i_a)$, define
    \begin{align}
        e_I &:= e_{i_1} \otimes \cdots \otimes e_{i_a},\\
        \rho_a(I) &:= 1 + \sum_{r=1}^a (i_r - 1) d^{a-r}.
    \end{align}
    Let $f_1, \ldots, f_{d^a}$ be the standard basis of $\mathbb{R}^{d^a}$. Define $\operatorname{vec}_a : \left(\mathbb{R}^d \right)^{\otimes a} \to \mathbb{R}^{d^a}$ by
    \begin{equation}
        \operatorname{vec}_a(e_I) = f_{\rho_a(I)}
    \end{equation}
    and extend linearly, with $e_{\emptyset}=1$ and $\operatorname{vec}_0$ the identity on $\mathbb{R}$. For $a,b\geq0$, define $\operatorname{Mat}_{a,b} : \left(\mathbb{R}^d \right)^{\otimes(a + b)} \to \mathbb{R}^{d^a \times d^b}$ by
    \begin{equation}
        \operatorname{Mat}_{a,b}(U \otimes V) = \operatorname{vec}_a(U) \operatorname{vec}_b(V)^\top,
    \end{equation}
    extended linearly to $\left(\mathbb{R}^d\right)^{\otimes (a+b)}$.
\end{definition}

\begin{theorem}[Prefix-suffix factorisation of a signature level]\label{thm:main}
    Let $k = a + b$, with $a \geq 1$ and $b \geq 0$. For $1 \leq i \leq n$ and $0 \leq j < a$ define the matrices $L \in \mathbb{R}^{d^a \times na}$ and $R \in \mathbb{R}^{na \times d^b}$ by
    \begin{align}
        L_{:, (i-1)a + j + 1} &:= \operatorname{vec}_a \left(P_{i-1}^{a-1-j} \otimes v_i^{\otimes (j+1)}\right),\\
        R_{(i-1)a + j + 1, :} &:= \operatorname{vec}_b \left(\sum_{\ell = 0}^b \frac{v_i^{\otimes \ell} \otimes Q_i^{b - \ell}}{(j + \ell + 1)!}\right)^\top.
    \end{align}
    Then the $k$-th level of the signature admits the factorisation
    \begin{equation}
        \operatorname{Mat}_{a,b}(S^k) = LR.
    \end{equation}
\end{theorem}

\begin{proof}
    Note that
    \begin{equation}\label{eq:signature_cut}
        S^k=\int_{t_0}^{t_n} S^{a-1}_{t_0,t}\otimes dX_t\otimes S^b_{t,t_n}.
    \end{equation}
    For $t \in [t_{i-1}, t_i]$, write $t = t_{i-1} + u(t_i - t_{i-1})$ for $u \in [0,1]$, so that $dX_t = v_i du$. By Chen's identity,
    \begin{equation}
        S_{t_0, t} = P_{i-1} \otimes \exp(uv_i), \qquad S_{t,t_n} = \exp((1-u)v_i) \otimes Q_i.
    \end{equation}
    It follows that
    \begin{align}
        S^k &= \sum_{i=1}^n \int_{0}^1 \left(P_{i-1} \otimes \exp(uv_i)\right)^{a-1} \otimes v_i du \otimes \left(\exp((1-u)v_i) \otimes Q_i\right)^b\\
        &= \sum_{i=1}^n \int_{0}^1 \left(\sum_{j=0}^{a-1} \frac{u^j}{j!} P_{i-1}^{a-1-j} \otimes v_i^{\otimes j}\right) \otimes v_i du \otimes \left(\sum_{\ell = 0}^b \frac{(1-u)^\ell}{\ell!} v_i^{\otimes \ell} \otimes Q_i^{b - \ell}\right)\\
        &= \sum_{i=1}^n \sum_{j=0}^{a-1} \sum_{\ell = 0}^b \left(\int_{0}^1 \frac{u^j (1-u)^\ell}{j! \ell!} du\right) P_{i-1}^{a-1-j}\otimes v_i^{\otimes (j + \ell + 1)} \otimes Q_i^{b-\ell}\label{eq:prefix_suffix_integral_expansion}\\
        &= \sum_{i=1}^n \sum_{j=0}^{a-1} \sum_{\ell = 0}^b \frac{1}{(j + \ell + 1)!} P_{i-1}^{a-1-j}\otimes v_i^{\otimes (j + \ell + 1)} \otimes Q_i^{b-\ell}\\
        &= \sum_{i=1}^n \sum_{j=0}^{a-1} P_{i-1}^{a-1-j}\otimes v_i^{\otimes (j+1)} \otimes \left( \sum_{\ell = 0}^b \frac{v_i^{\otimes \ell} \otimes Q_i^{b-\ell}}{(j + \ell + 1)!} \right).
    \end{align}
    The result follows by flattening the tensors.
\end{proof}

\subsection{The prefix-suffix algorithm}\label{sec:horner_prefix_suffix}

Theorem~\ref{thm:main} gives a procedure for computing signature levels by forming $L$ and $R$ and applying matrix multiplication. In particular, this procedure can be used to compute truncated signatures. For a given truncation depth $m\geq1$, choose $0\leq m_0<m$. For each $m_0 < k \leq m$ choose integers $a_k\geq1$, $b_k\geq0$ with $a_k+b_k=k$ and define
\begin{equation}\label{eq:preparation_depths}
    m_P:=\max\left\{m_0,\max_{m_0 < k \leq m}(a_k-1)\right\}, \qquad m_Q:=\max_{m_0 < k \leq m}b_k.
\end{equation}
Compute the prefixes $P_i^{\leq m_P}$ and suffixes $Q_i^{\leq m_Q}$ using Horner updates. The prefix $P_n^{\leq m_0}=S_{t_0,t_n}^{\leq m_0}$ gives the signature levels up to $m_0$. The remaining levels can then be computed by applying Theorem \ref{thm:main}. The full procedure is outlined in Algorithm~\ref{alg:horner_prefix_suffix}.

\begin{algorithm}[H]
\caption{The prefix-suffix algorithm}
\label{alg:horner_prefix_suffix}
\begin{algorithmic}[1]
\Require Increments $v_1, \ldots, v_n \in \mathbb{R}^d$, depth $m\geq1$, $0\leq m_0<m$, and splits $(a_k,b_k)$ for $m_0 < k \leq m$ as above.
\State Set $m_P,m_Q$ as in \eqref{eq:preparation_depths}
\State $P_0^{\leq m_P} \gets 1, \quad Q_n^{\leq m_Q} \gets 1$
\For{$i = 1, \ldots, n$}
    \State $P_i^{\leq m_P} \gets P_{i-1}^{\leq m_P} \otimes \exp(v_i)$
\EndFor
\For{$i = n, n-1, \ldots, 1$}
    \State $Q_{i-1}^{\leq m_Q} \gets \exp(v_i) \otimes Q_i^{\leq m_Q}$
\EndFor
\For{$k = 0, \ldots, m_0$}
    \State $S^k \gets P_n^k$
\EndFor
\For{$k = m_0+1, \ldots, m$}
    \State $a\gets a_k, \quad b\gets b_k$
    \For{$i = 1, \ldots, n$}
        \For{$j = 0, \ldots, a-1$}
            \State $\tau \gets (i-1)a+j+1$
            \State $L_{:,\tau} \gets \operatorname{vec}_a\!\left(P_{i-1}^{a-1-j} \otimes v_i^{\otimes(j+1)}\right)$
            \State $H \gets 1$
            \For{$\ell = 1, \ldots, b$}
                \State $H \gets Q_i^\ell + \dfrac{v_i \otimes H}{j+b-\ell+2}$
            \EndFor
            \State $R_{\tau,:} \gets \operatorname{vec}_b(H)^\top/(j+1)!$
        \EndFor
    \EndFor
    \State $M \gets \operatorname{matmul}(L, R)$
    \State $S^k \gets \operatorname{Mat}_{a,b}^{-1}(M)$
\EndFor
\State \Return $(S^0, \ldots, S^m)$
\end{algorithmic}
\end{algorithm}

\begin{assumption}[Matrix multiplication]\label{ass:matrix_multiplication}
    For some fixed $2<\omega\leq3$, $s\times s$ matrices can be multiplied in $\mathcal{O}(s^\omega)$ arithmetic operations. To multiply matrices of dimensions $M\times K$ and $K\times N$, where $M,K,N\geq1$, partition them into square blocks of size at most $q\times q$, where $q:=\min\{M,K,N\}$, padding with zeros if necessary.
\end{assumption}

Under Assumption~\ref{ass:matrix_multiplication}, the rectangular product of matrices of dimensions $M \times K$ and $K \times N$ requires $\mathcal{O}(MKN/q^3)$ block products, each costing $\mathcal{O}(q^\omega)$ operations. Hence the rectangular product costs
\begin{equation}\label{eq:rectangular_block_estimate}
    \mathcal{O}\!\left(\frac{MKN}{q^{3-\omega}}\right).
\end{equation}

\begin{samepage}
\begin{theorem}[Complexity of the prefix-suffix algorithm]\label{thm:horner_prefix_suffix_complexity}
    Let $n\geq1$, $d\geq2$ and $m\geq2$. Suppose Assumption~\ref{ass:matrix_multiplication} holds. Choose $m_0=\lfloor m/2\rfloor$ and the balanced splits $a_k=\lceil k/2\rceil$, $b_k=\lfloor k/2\rfloor$ for $m_0<k\leq m$. Then Algorithm~\ref{alg:horner_prefix_suffix} requires
    \begin{equation}\label{eq:signature_complexity}
        \mathcal{O}\!\left(\frac{nm d^m}{\min\{d^{\lfloor m/2\rfloor},nm\}^{3-\omega}}\right)
    \end{equation}
    arithmetic operations. If $nm\geq d^{\lfloor m/2\rfloor}$, the arithmetic complexity is
    \begin{equation}\label{eq:signature_complexity_even}
        \mathcal{O}\!\left(nm d^{m-(3-\omega)\lfloor m/2\rfloor}\right).
    \end{equation}
    If square matrix multiplication uses $\mathcal{O}(q^2)$ auxiliary storage, the algorithm requires $\mathcal{O}(nm d^{\lceil m/2\rceil}+d^m)$ working memory.
\end{theorem}

\begin{proof}
    See Appendix~\ref{app:prefix_suffix_complexity}.
\end{proof}
\end{samepage}

\begin{remark}
    For $a=b=1$, Theorem~\ref{thm:main} recovers the level-two decomposition of Galuppi and Santarsiero~\cite[Proposition~3.10]{galuppi2024rank}. For $b\geq2$, the tensors forming the rows of $R$ in Theorem~\ref{thm:main} are instances of the weighted-signature family introduced in~\cite[Definition~3.11]{galuppi2024rank}. This family also gives a factorisation into more than two matrices. It is natural to question whether this deeper factorisation can lower complexity further. We give the exact factorisation of a signature level into $r \geq 2$ factors in Appendix \ref{sec:multiple_factors}, and show that choosing $r > 2$ offers no asymptotic benefit over the prefix-suffix algorithm.
\end{remark}

\subsection{Legendre basis}\label{sec:legendre_factorisation}

Fix segment $i$ and write $t=t_{i-1}+u(t_i-t_{i-1})$ for $u\in[0,1]$. Define
\begin{equation}\label{eq:legendre_segment_polynomials}
    p_i(u):=P_{i-1}\otimes\exp(uv_i),\qquad q_i(u):=\exp((1-u)v_i)\otimes Q_i,
\end{equation}
such that $p_i(u)=S_{t_0,t}$ and $q_i(u)=S_{t,t_n}$, with $p_i(0)=P_{i-1}$, $p_i(1)=P_i$, $q_i(0)=Q_{i-1}$ and $q_i(1)=Q_i$. Write $p_i^j(u)$ and $q_i^j(u)$ for their level-$j$ tensors. The expansions in the proof of Theorem~\ref{thm:main} give
\begin{equation}
    p_i^{a-1}(u)=\sum_{j=0}^{a-1}\alpha_{i,j}\frac{u^j}{j!},\qquad q_i^b(u)=\sum_{\ell=0}^{b}\beta_{i,\ell}\frac{(1-u)^\ell}{\ell!},
\end{equation}
where
\begin{equation}
    \alpha_{i,j}:=P_{i-1}^{a-1-j}\otimes v_i^{\otimes j},\qquad \beta_{i,\ell}:=v_i^{\otimes\ell}\otimes Q_i^{b-\ell}.
\end{equation}
With this notation, the level-$k$ signature in \eqref{eq:prefix_suffix_integral_expansion} is
\begin{equation}\label{eq:legendre_dense_pairing}
    S^k=\sum_{i=1}^n\int_0^1 p_i^{a-1}(u)\otimes v_i\otimes q_i^b(u)\,du
    =\sum_{i=1}^n\sum_{j=0}^{a-1}\sum_{\ell=0}^{b}\frac{\alpha_{i,j}\otimes v_i\otimes\beta_{i,\ell}}{(j+\ell+1)!}.
\end{equation}
In this form, every prefix term $\alpha_{i,j}$ of order $j$ appears with every suffix term $\beta_{i,\ell}$ of order $\ell$. Note that the coefficients of the tensor integral in \eqref{eq:legendre_dense_pairing} are the $L^2([0,1])$ inner product of scalar polynomials. It is therefore natural to expand the prefix and suffix tensors in a basis orthogonal for this inner product. Let $p_i^{a-1}=\sum_{r=0}^{a-1}\widehat p_{r,i}\ell_r$ and $q_i^b=\sum_{s=0}^{b}\widehat q_{s,i}\ell_s$, where $\ell_r$ is the shifted Legendre polynomial normalised by $\ell_r(1)=1$. Since $\int_0^1\ell_r(u)\ell_s(u)\,du=\delta_{rs}/(2r+1)$, it follows that
\begin{equation}\label{eq:legendre_pairing_preview}
    S^k=\sum_{i=1}^n\sum_{r=0}^{\min(a-1,b)}\frac{\widehat p_{r,i}\otimes v_i\otimes\widehat q_{r,i}}{2r+1},
\end{equation}
reducing the double sum in \eqref{eq:legendre_dense_pairing} to a single sum. The following theorem gives an explicit form for the Legendre coefficients $\widehat p_{r,i}$ and $\widehat q_{r,i}$.\par\medskip

\begin{theorem}[Legendre form of the prefix-suffix factorisation]\label{thm:legendre_factorisation}
    Let $k=a+b$, with $a\geq1$, $b\geq0$, and let $r_{\max}=\min(a-1,b)$. For $r\geq0$, define the normalised weights
    \begin{equation}\label{eq:legendre_weights}
        \nu_r(u):=\frac{(2r+1)!}{(r!)^2}u^r(1-u)^r,\qquad \int_0^1\nu_r(u)\,du=1.
    \end{equation}
    For $0\leq r\leq r_{\max}$ and $1\leq i\leq n$, define the weighted prefix and suffix averages
    \begin{equation}\label{eq:legendre_averages}
        P^\star_{r,i}:=\int_0^1 \nu_r(u)p_i^{a-1-r}(u)\,du,\qquad Q^\star_{r,i}:=\int_0^1 \nu_r(u)q_i^{b-r}(u)\,du.
    \end{equation}
    Then the Legendre coefficients of the prefix and suffix polynomials satisfy
    \begin{equation}\label{eq:legendre_coefficients}
        \widehat p_{r,i}=\frac{r!}{(2r)!}P^\star_{r,i}\otimes v_i^{\otimes r},\qquad \widehat q_{r,i}=(-1)^r\frac{r!}{(2r)!}v_i^{\otimes r}\otimes Q^\star_{r,i},
    \end{equation}
    and the $k$-th level of the signature can be written as
    \begin{equation}\label{eq:legendre_factorisation}
        S^k=\sum_{r=0}^{r_{\max}}\lambda_r\sum_{i=1}^n P^\star_{r,i}\otimes v_i^{\otimes(2r+1)}\otimes Q^\star_{r,i},\qquad \lambda_r=\frac{(-1)^r(r!)^2}{(2r)!(2r+1)!}.
    \end{equation}
\end{theorem}

\begin{proof}
    By orthogonality and $\int_0^1\ell_r(u)^2\,du=1/(2r+1)$, the coefficient of $\ell_r$ in any polynomial $f$ is given by
    \begin{equation}\label{eq:legendre_projection_coefficient}
        \widehat f_r=(2r+1)\int_0^1 f(u)\ell_r(u)\,du,
    \end{equation}
    where the integral is taken coordinatewise for tensors. By repeated integration by parts and Rodrigues' formula,
    \begin{equation}\label{eq:legendre_projection_derivative}
        \int_0^1f(u)\ell_r(u)\,du=\frac1{r!}\int_0^1u^r(1-u)^r f^{(r)}(u)\,du=\frac{r!}{(2r+1)!}\int_0^1\nu_r(u)f^{(r)}(u)\,du.
    \end{equation}
    By differentiating \eqref{eq:legendre_segment_polynomials}, we have
    \begin{equation*}
        \frac{d^r}{du^r}p_i^{a-1}(u)=p_i^{a-1-r}(u)\otimes v_i^{\otimes r},\qquad \frac{d^r}{du^r}q_i^b(u)=(-1)^r v_i^{\otimes r}\otimes q_i^{b-r}(u).
    \end{equation*}
    Applying \eqref{eq:legendre_projection_coefficient} and \eqref{eq:legendre_projection_derivative} gives \eqref{eq:legendre_coefficients}, and \eqref{eq:legendre_factorisation} follows by substituting into \eqref{eq:legendre_pairing_preview}.
\end{proof}

In practice, the weighted averages $P^\star_{r,i}$, $Q^\star_{r,i}$ in Theorem~\ref{thm:legendre_factorisation} can be computed recursively from the path increments. Proposition~\ref{prop:weighted_avg_recurrences} in Appendix~\ref{app:legendre_factors} gives the required recurrences.\par\medskip

\subsection{Compact matrix representation}\label{sec:compact_legendre}

Recall that the signature of a linear segment contains repeated entries. Given a linear segment $v$, we have
\begin{equation}
    \sigma\cdot v^{\otimes k}=v^{\otimes k}
\end{equation}
for all permutations $\sigma$ permuting the letters of an indexing word. This is precisely the symmetry exploited by Horner's algorithm compared to a direct implementation of Chen's relation \cite{kidger2021signatory}. The same symmetry is present in Theorem~\ref{thm:main} through the $v_i^{\otimes(j+\ell+1)}$ term in \eqref{eq:prefix_suffix_integral_expansion}, and in Theorem \ref{thm:legendre_factorisation} through the $v_i^{\otimes (2r+1)}$ term in \eqref{eq:legendre_factorisation}. We remove this symmetry by combining equal coefficients in $v_i^{\otimes (2r+1)}$ and indexing the resulting structure by multisets of letters rather than words. We sketch this construction below. Recall the definition of $\rho_a$ from Definition \ref{def:tensor_flattening}.\par\medskip

\begin{definition}[Tensor compression and decompression]\label{def:signature_compression}
    Let $k=a+b$, $a\geq1$, $b\geq0$ and $0\leq r\leq\min(a-1,b)$. Let $\mu(m)$ denote the multiset of letters in a word $m$. Consider a matrix $M\in\mathbb{R}^{d^a\times d^b}$ whose entries $M_{\rho_a(wx),\rho_b(yz)}$ are invariant under permutations of $xy$, where
    \begin{equation*}
        |w|=a-1-r,\qquad |x|=r+1,\qquad |y|=r,\qquad |z|=b-r.
    \end{equation*}
    Define the compression $\mathcal{C}_r$ of such a matrix and the decompression $\mathcal{D}_r$ of a compact array $Z$ by
    \begin{equation}\label{eq:compression_decompression}
        (\mathcal{C}_r M)_{(w,\mu(xy)),z}:=M_{\rho_a(wx),\rho_b(yz)},
        \qquad
        (\mathcal{D}_r Z)_{\rho_a(wx),\rho_b(yz)}:=Z_{(w,\mu(xy)),z}.
    \end{equation}
    The compact array has dimensions $d^{a-1-r}\binom{d+2r}{2r+1}\times d^{b-r}$. By the symmetry of $M$, compression is well defined and
    \begin{equation*}
        \mathcal{D}_r\mathcal{C}_r M=M,\qquad
        \mathcal{C}_r\mathcal{D}_r Z=Z.
    \end{equation*}
    For $r<\min(a-1,b)$, define the partial decompression operator $\mathcal{P}_r:=\mathcal{C}_r\mathcal{D}_{r+1}$. It maps an order-$(r+1)$ compact array to an order-$r$ array by
    \begin{equation*}
        (\mathcal{P}_r Z)_{(w'x,\mu),yz'}:=Z_{(w',\mu\uplus\{x\}\uplus\{y\}),z'},
    \end{equation*}
    where $|w'|=a-2-r$, $|\mu|=2r+1$, $|z'|=b-1-r$, $x,y$ are letters and $\uplus$ denotes the disjoint union of multisets.
\end{definition}

Let $w$ and $z$ be words of lengths $a-1-r$ and $b-r$, and let $\mu$ be a multiset of $2r+1$ letters. Write $v_i^\mu:=\prod_{x\in\mu}(v_i)_x$, counting repetitions. Define matrices $L_r$ and $R_r$ by
\begin{equation}\label{eq:legendre_factors}
    (L_r)_{(w,\mu),i}:=(P^\star_{r,i})^w v_i^\mu,\qquad
    (R_r)_{i,z}:=(Q^\star_{r,i})^z.
\end{equation}
These matrices have dimensions $d^{a-1-r}\binom{d+2r}{2r+1}\times n$ and $n\times d^{b-r}$ respectively. Their matrix product is
\begin{equation}\label{eq:legendre_factor_product}
    (L_rR_r)_{(w,\mu),z}
    =\sum_{i=1}^n (P^\star_{r,i})^w v_i^\mu (Q^\star_{r,i})^z.
\end{equation}
For fixed $w$ and $z$, the product \eqref{eq:legendre_factor_product} computes $\binom{d+2r}{2r+1}$ dot products over the segments, compared with $d^{2r+1}$ for the full uncompressed tensor. For the $r$-th term in \eqref{eq:legendre_factorisation}, let
\begin{equation*}
    M_r:=\operatorname{Mat}_{a,b}\!\left(\sum_{i=1}^nP^\star_{r,i}\otimes v_i^{\otimes(2r+1)}\otimes Q^\star_{r,i}\right).
\end{equation*}
The symmetry of $v_i^{\otimes(2r+1)}$ gives $\mathcal{C}_r M_r=L_rR_r$ and hence $M_r=\mathcal{D}_r(L_rR_r)$. Therefore
\begin{equation}\label{eq:legendre_compact_signature}
    \operatorname{Mat}_{a,b}(S^k)=\sum_{r=0}^{r_{\max}}\lambda_r\,\mathcal{D}_r(L_rR_r).
\end{equation}

This expression can be computed recursively by partial decompression, using the following property of the decompression operators.

\begin{prop}[Partial decompression]\label{prop:partial_decompression}
    Under the assumptions of Definition~\ref{def:signature_compression}, let $r_{\max}=\min(a-1,b)$. The decompression and partial decompression operators satisfy
    \begin{equation*}
        \mathcal{D}_r\mathcal{P}_r=\mathcal{D}_{r+1}\quad(0\leq r<r_{\max}),
        \qquad
        \mathcal{D}_r=\mathcal{D}_0\mathcal{P}_0\mathcal{P}_1\cdots\mathcal{P}_{r-1}\quad(1\leq r\leq r_{\max}).
    \end{equation*}
\end{prop}

Consequently, \eqref{eq:legendre_compact_signature} can be evaluated by recursively decompressing and summing,
\begin{align}\label{eq:legendre_compact_recursion}
    Z_{r_{\max}}&=\lambda_{r_{\max}}L_{r_{\max}}R_{r_{\max}},\\
    Z_r&=\lambda_rL_rR_r+\mathcal{P}_r Z_{r+1}\quad(0\leq r<r_{\max}),\\
    \operatorname{Mat}_{a,b}(S^k)&=\mathcal{D}_0Z_0.
\end{align}
Algorithm~\ref{alg:truncated_sig} uses this recursion.

\begin{algorithm}[H]
\caption{Compact Legendre form of the prefix-suffix algorithm}\label{alg:truncated_sig}
\begin{algorithmic}[1]
\Require $v$, $m$, $m_0$, $(a_k,b_k)_{k=m_0+1}^m$
\State Compute $S^{\leq m_0}$ from $v$ using Horner's algorithm
\For{$k=m_0+1,\ldots,m$}
    \State $(a,b,r_{\max})\gets(a_k,b_k,\min(a_k-1,b_k))$
    \State Compute $P^\star_{r,i}(w)$ recursively for $r+|w|\leq a-1$ \Comment{See Prop.~\ref{prop:weighted_avg_recurrences}}
    \State Compute $Q^\star_{r,i}(w)$ recursively for $r+|w|\leq b$ \Comment{See Prop.~\ref{prop:weighted_avg_recurrences}}
    \State Compute $v_i^\mu$ for odd $|\mu|\leq2r_{\max}+1$
    \For{$r=r_{\max},\ldots,0$}
        \State Construct $L_r,R_r$ using \eqref{eq:legendre_factors}
        \State $Z_r\gets\lambda_r L_r R_r$
        \State $Z_r\gets Z_r+\mathcal{P}_r Z_{r+1}$ if $r<r_{\max}$
    \EndFor
    \State $S^k\gets \operatorname{Mat}_{a,b}^{-1}(\mathcal{D}_0 Z_0)$
\EndFor
\State \Return $S^{\leq m}$
\end{algorithmic}
\end{algorithm}

\begin{theorem}[Complexity of the compact Legendre form of prefix-suffix]\label{thm:legendre_complexity}
    Let $d\geq2$, $n\geq1$ and $m\geq2$. Suppose Assumption~\ref{ass:matrix_multiplication} holds. Choose $m_0=\lfloor m/2\rfloor$ and the balanced splits $a_k=\lfloor k/2\rfloor$, $b_k=\lceil k/2\rceil$. For fixed $d$, Algorithm~\ref{alg:truncated_sig} requires
    \begin{equation}\label{eq:legendre_complexity}
        \mathcal{O}_d\!\left(\frac{n d^m}{\min\{n,d^{m/2}\}^{3-\omega}}\right)
    \end{equation}
    arithmetic operations. When $n\geq d^{m/2}$, this reduces to $\mathcal{O}_d(nd^{(\omega-1)m/2})$. If square matrix multiplication uses $\mathcal{O}(q^2)$ auxiliary storage, the algorithm requires $\mathcal{O}_d(nd^{m/2}+d^m)$ working memory. Moreover, the arithmetic complexity can be bounded uniformly over $d\geq2$, by
    \begin{equation}\label{eq:legendre_complexity_uniform}
        \mathcal{O}\!\left(\frac{nd^m}{\min\{n,d\}^{3-\omega}}\right).
    \end{equation}
    When $n \geq d$, this reduces to $\mathcal{O}(nd^{m-3+\omega})$.
\end{theorem}

\begin{proof}
    See Appendix~\ref{app:legendre_complexity}.
\end{proof}

\begin{remark}
    Strassen's algorithm gives $\omega=\log_2 7$~\cite{strassen1969gaussian}, whilst the bound $\omega<2.371339$ from~\cite{alman2025asymmetry} gives $\mathcal{O}_d(nd^{0.686m})$ operations for fixed $d$ and $n\geq d^{m/2}$.
\end{remark}

\subsection{Backpropagation}

Let $\mathcal{L}$ be a differentiable scalar function of $S^{\leq m}$, and write $\bar Z:=\partial\mathcal{L}/\partial Z$ for the adjoint of a quantity $Z$. For any matrix product $G=LR$, the product rule gives
\begin{equation}\label{eq:matrix_backprop}
    \bar L=\bar G R^\top,\qquad \bar R=L^\top \bar G.
\end{equation}
Reversing the construction of $S^{\leq m_0}$ through Horner's algorithm and reversing the recursions for $P^\star$ and $Q^\star$ given in Proposition \ref{prop:weighted_avg_recurrences} gives a backpropagation algorithm for truncated signatures. Algorithm \ref{alg:sig_backprop} outlines the procedure.

\begin{algorithm}[H]
\caption{Backpropagation through Algorithm \ref{alg:truncated_sig}}\label{alg:sig_backprop}
\begin{algorithmic}[1]
\Require $v$, $m$, $m_0$, $(a_k,b_k)_{k=m_0+1}^m$, $S^{\leq m_0}$, $\bar S^1,\ldots,\bar S^m$
\State Compute $\bar v$ by backpropagating $(0,\bar S^1,\ldots,\bar S^{m_0})$ through Horner's algorithm
\For{$k=m_0+1,\ldots,m$}
    \State $(a,b,r_{\max})\gets(a_k,b_k,\min(a_k-1,b_k))$
    \State Compute $P^\star_{r,i}(w)$ recursively for $r+|w|\leq a-1$ \Comment{See Prop.~\ref{prop:weighted_avg_recurrences}}
    \State Compute $Q^\star_{r,i}(w)$ recursively for $r+|w|\leq b$ \Comment{See Prop.~\ref{prop:weighted_avg_recurrences}}
    \State Compute $v_i^\mu$ for odd $|\mu|\leq2r_{\max}+1$
    \State $\bar P^\star_{r,i}(w),\ \bar Q^\star_{r,i}(z),\ \overline{v_i^\mu}\gets 0, \quad \forall r,i,w,z,\mu$
    \State $\bar Z_0\gets\mathcal D_0^\top\operatorname{Mat}_{a,b}(\bar S^k)$
    \For{$r=0,\ldots,r_{\max}$}
        \State Construct $L_r,R_r$ using \eqref{eq:legendre_factors}
        \State $G_r\gets\lambda_r\bar Z_r$
        \State $(\bar L_r,\bar R_r)\gets(G_rR_r^\top,L_r^\top G_r)$
        \For{$i=1,\ldots,n$}
            \State $H_i\gets\bigl((\bar L_r)_{(w,\mu),i}\bigr)_{w,\mu}\qquad \forall |w|=a-1-r,\ |\mu|=2r+1$
            \State $(\bar P^\star_{r,i}(w))_w\mathrel{+}=H_i(v_i^\mu)_\mu$ \Comment{Reverse \eqref{eq:legendre_factors}}
            \State $(\overline{v_i^\mu})_\mu\mathrel{+}=H_i^\top(P^\star_{r,i}(w))_w$
        \EndFor
        \State $(\bar Q^\star_{r,i}(z))_{i,z}\mathrel{+}=\bar R_r\qquad \forall |z|=b-r$
        \State $\bar Z_{r+1}\gets \mathcal{P}_r^\top\bar Z_r$ if $r<r_{\max}$
    \EndFor
    \State Accumulate into $\bar{v}$ by reversing $P^\star,Q^\star$ recurrences
    \State Accumulate into $\bar v$ by reversing the construction of $v_i^\mu$
\EndFor
\State \Return $\bar v$
\end{algorithmic}
\end{algorithm}

\begin{prop}[Complexity of the backward pass]\label{prop:legendre_backward_complexity}
    Under the assumptions of Theorem~\ref{thm:legendre_complexity}, Algorithm~\ref{alg:sig_backprop} has the same arithmetic complexity and memory bounds as Algorithm~\ref{alg:truncated_sig}.
\end{prop}

\begin{proof}
    See Appendix~\ref{app:legendre_complexity}.
\end{proof}

\section{Individual signature coefficients}\label{sec:word_coefficients}

Given a word $I=(i_1,\ldots,i_m)$, suppose we are interested in computing a single coefficient $S^I$. This requires only one entry of the matrix product in Theorem~\ref{thm:main}. Split $I=wyz$ at its middle letter $y$, so that the lengths of $w$ and $z$ differ by at most one. From \eqref{eq:legendre_pairing_preview}, it follows that
\begin{equation}\label{eq:word_pairing}
    S^I=\sum_{i=1}^n (v_i)_y \sum_{r=0}^{\min(|w|,|z|)}
    \frac{\widehat p^{\mkern3mu w}_{r,i}\widehat q^{\mkern3mu z}_{r,i}}{2r+1}.
\end{equation}
The coefficients $\widehat p^{\mkern3mu w}_{r,i}$ and $\widehat q^{\mkern3mu z}_{r,i}$ can be computed recursively from path increments. Proposition~\ref{prop:word_legendre_recurrences} in Appendix~\ref{app:legendre_factors} gives the required recurrences.

\begin{remark}
    For a single coefficient, Proposition~\ref{prop:word_legendre_recurrences} computes the required Legendre coefficients using scalar recurrences, and \eqref{eq:word_pairing} evaluates their inner products. No matrix multiplication is required in the resulting algorithm.
\end{remark}

\begin{theorem}[Complexity of the prefix-suffix algorithm for a single coefficient]\label{thm:word_forward_complexity}
    Let $I=wyz$ be a word of length $m\geq2$, with $|w|=\lfloor(m-1)/2\rfloor$, $|y|=1$ and $|z|=\lceil(m-1)/2\rceil$. For a path of length $n$, the prefix-suffix algorithm for a single coefficient computes $S^I$ using $\tfrac{1}{2}nm^2+\mathcal{O}(nm)$ scalar multiplications and $\mathcal{O}(nm)$ working memory.
\end{theorem}

For comparison, Horner's algorithm \eqref{eq:horner_coef} for a single coefficient requires $nm^2 + \mathcal{O}(nm)$ multiplications. The corresponding backpropagation algorithm is given by reversing \eqref{eq:word_pairing} and the recurrences for $\widehat p^{\mkern3mu w}_{r,i}$ and $\widehat q^{\mkern3mu z}_{r,i}$.

\begin{theorem}[Backward complexity for a single coefficient]\label{thm:word_backward_complexity}
    Under the assumptions of Theorem~\ref{thm:word_forward_complexity}, let $\bar S^I=\partial\mathcal{L}/\partial S^I$ be the adjoint. The backward prefix-suffix algorithm for a single coefficient computes the increment adjoints $\bar v_1,\ldots,\bar v_n$ using $\tfrac{5}{4}nm^2+\mathcal{O}(nm)$ scalar multiplications and $\mathcal{O}(nm^2)$ working memory, excluding the forward evaluation of $S^I$.
\end{theorem}

For comparison, backpropagating through Horner's algorithm for a single coefficient requires $\frac{7}{2}nm^2 + \mathcal{O}(nm)$ multiplications.

\section{Runtime results}\label{sec:runtime_results}

We implement both algorithms in \texttt{pySigLib}~\cite{shmelev2025pysiglib} version \texttt{4.2.0} and compare them with Horner's method. The experiments in this section use single precision on an Intel i7-13700H CPU and an NVIDIA RTX 4060 GPU. We vary the path dimension and the depth of the truncated signature or length of the coefficient. Appendix~\ref{app:float64} reports the corresponding double-precision experiments.

\subsection{Truncated signatures}

\begin{figure}[htbp]
    \centering
    \includegraphics[width=0.94\linewidth]{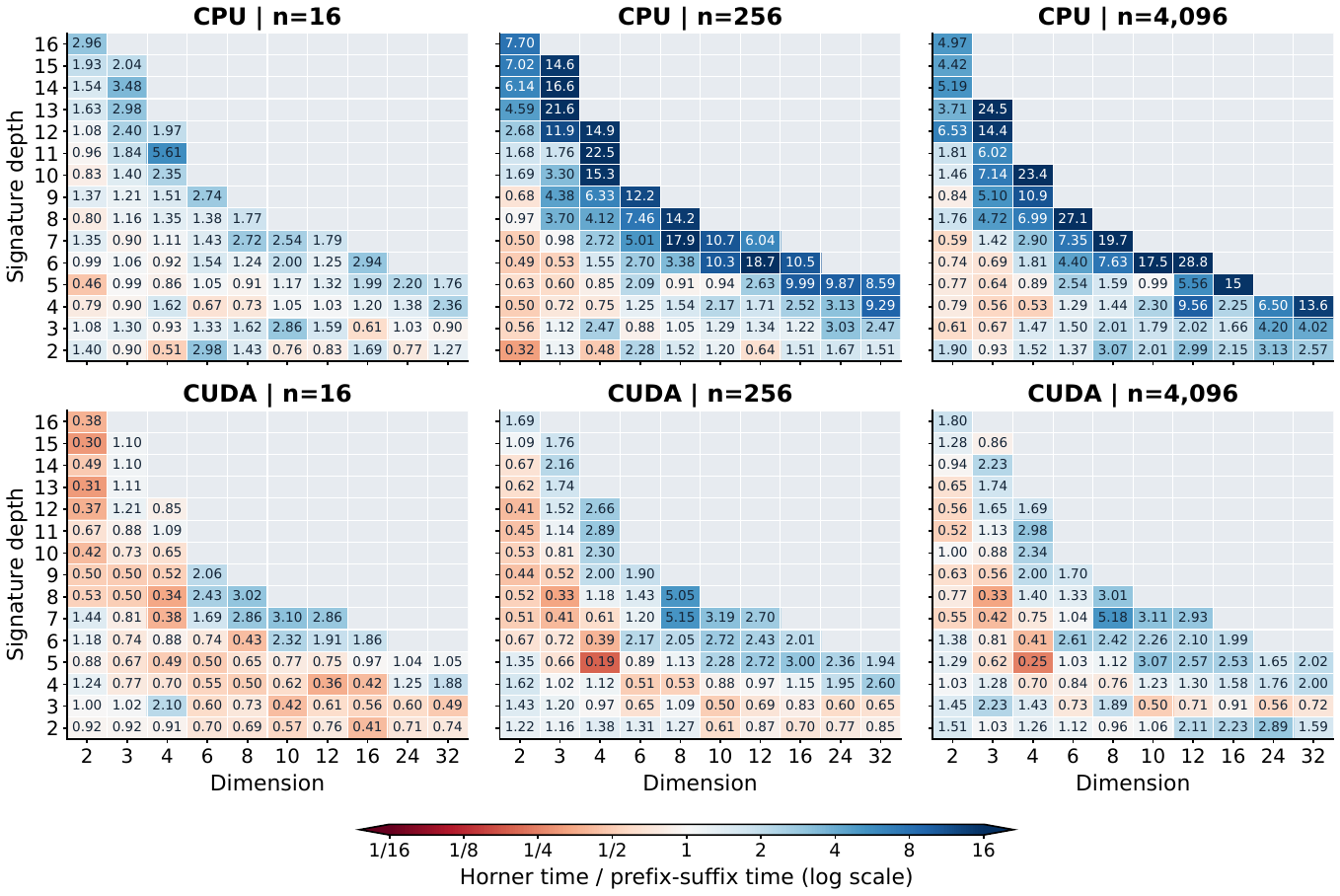}
    \caption{Speedup of the prefix-suffix algorithm over Horner. Blue indicates a speedup. All cells use a batch of 32 paths.}
    \label{fig:speedup}
\end{figure}

\begin{figure}[htbp]
    \centering
    \includegraphics[width=0.94\linewidth]{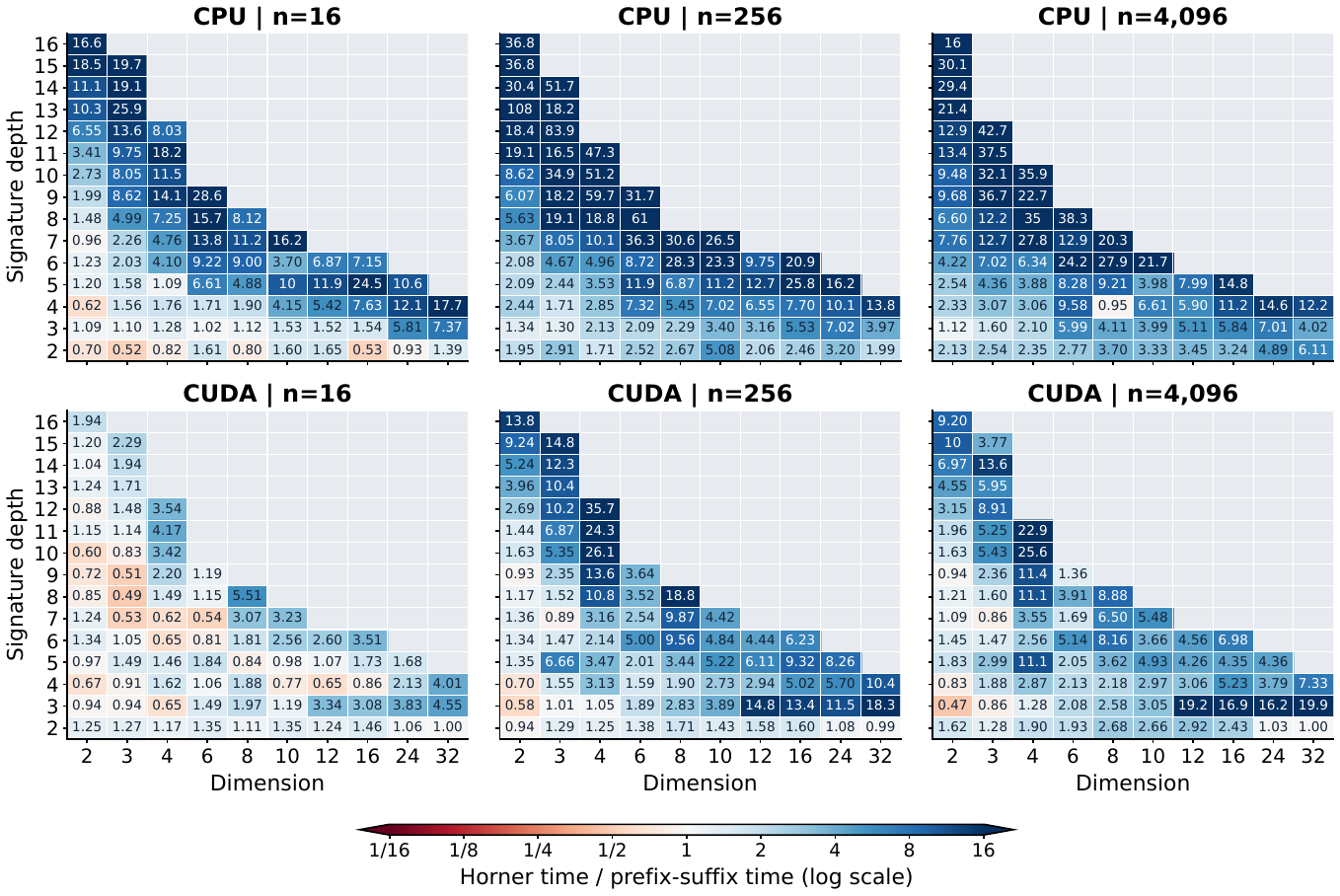}
    \caption{Speedup of the backward prefix-suffix algorithm over Horner. Blue indicates a speedup. All cells use a batch of 32 paths.}
    \label{fig:backprop_speedup}
\end{figure}

Figures~\ref{fig:speedup} and~\ref{fig:backprop_speedup} show the speedup of the prefix-suffix method over Horner's algorithm for $n=16,256$ and $4096$ segments. The split $a_k$, $b_k$ is chosen automatically by the implementation to minimise the observed runtime. Each cell reports the median Horner runtime divided by the median prefix-suffix runtime, using three samples per method. Tables~\ref{tab:truncated_speedup} and~\ref{tab:truncated_speedup_backward} summarise the results over the measured cells. On both CPU and CUDA, the median speedup is higher in the backward pass. On CPU, prefix-suffix is faster in $211$ of $220$ measured backward cells. CUDA forward has the smallest gains. Its median speedup rises from $0.74$ at $n=16$ to $1.14$ at $n=256$ and $1.29$ at $n=4096$, with the number of winning cells increasing from $24$ to $52$ out of $80$ cells.\par\medskip

We note that independently of the asymptotic improvement, observed speedups can arise due to practical aspects of the algorithm which allow for particularly efficient implementation. Highly optimised matrix multiplication routines can reuse factor entries in registers and cache, reducing stalls due to memory latency. In addition, indexing $L_r$ by multisets in \eqref{eq:legendre_factors} reduces the work of forming the factor and the number of entries read and written.

\begin{table}[htbp]
    \centering
    \small
    \setlength{\tabcolsep}{3pt}
    \begin{tabular}{l!{\vrule}rrrr!{\vrule}rrrr}
        \hline
        \multicolumn{1}{l!{\vrule}}{} & \multicolumn{4}{c!{\vrule}}{CPU} & \multicolumn{4}{c}{CUDA} \\
        $n$ & Wins/total & Median & Min & Max & Wins/total & Median & Min & Max \\
        \hline
        $16$ & $58/80$ & $1.34$ & $0.46$ & $5.61$ & $24/80$ & $0.74$ & $0.30$ & $3.10$ \\
        $256$ & $61/80$ & $2.37$ & $0.32$ & $22.54$ & $45/80$ & $1.14$ & $0.19$ & $5.15$ \\
        $4096$ & $55/69$ & $2.30$ & $0.53$ & $28.82$ & $52/80$ & $1.29$ & $0.25$ & $5.18$ \\
        \hline
    \end{tabular}
    \par\vspace{4pt}
    \caption{Single-precision forward speedups for truncated signatures. A win is a cell in Figure~\ref{fig:speedup} where prefix-suffix has a lower runtime than Horner. We report the fraction of winning cells and the median speed up and the minimum and maximum across measured cells.}
    \label{tab:truncated_speedup}
\end{table}

\begin{table}[htbp]
    \centering
    \small
    \setlength{\tabcolsep}{3pt}
    \begin{tabular}{l!{\vrule}rrrr!{\vrule}rrrr}
        \hline
        \multicolumn{1}{l!{\vrule}}{} & \multicolumn{4}{c!{\vrule}}{CPU} & \multicolumn{4}{c}{CUDA} \\
        $n$ & Wins/total & Median & Min & Max & Wins/total & Median & Min & Max \\
        \hline
        $16$ & $70/78$ & $4.93$ & $0.52$ & $28.58$ & $54/78$ & $1.24$ & $0.49$ & $5.51$ \\
        $256$ & $75/75$ & $7.70$ & $1.30$ & $107.60$ & $72/78$ & $3.45$ & $0.58$ & $35.75$ \\
        $4096$ & $66/67$ & $7.02$ & $0.95$ & $42.69$ & $71/77$ & $3.06$ & $0.47$ & $25.59$ \\
        \hline
    \end{tabular}
    \par\vspace{4pt}
    \caption{Single-precision backward speedups for truncated signatures. A win is a cell in Figure~\ref{fig:backprop_speedup} where prefix-suffix has a lower runtime than Horner. We report the fraction of winning cells and the median speed up and the minimum and maximum across measured cells.}
    \label{tab:truncated_speedup_backward}
\end{table}

\subsection{Individual coefficients}

\begin{figure}[htbp]
    \centering
    \includegraphics[width=0.94\linewidth]{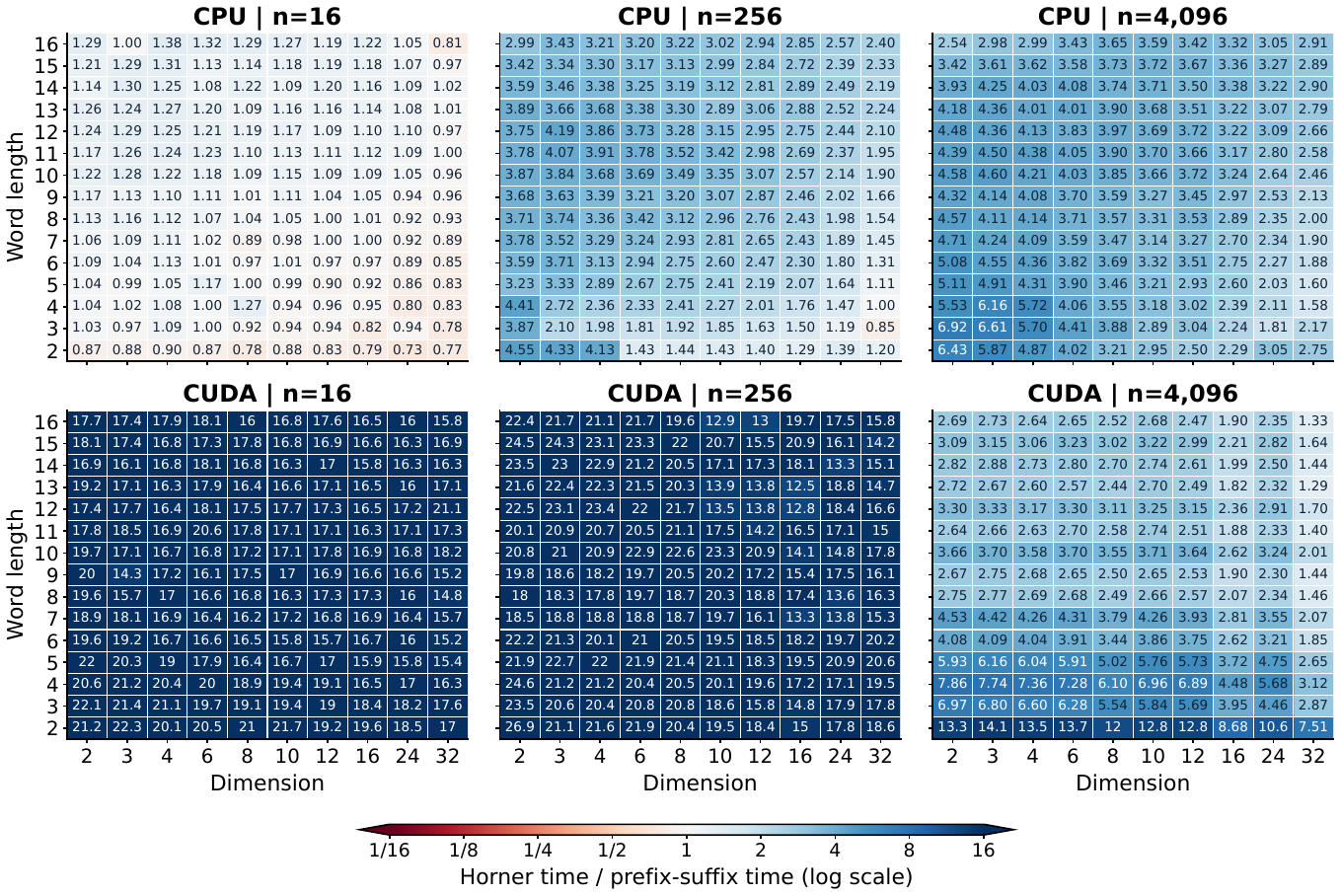}
    \caption{Speedup of the prefix-suffix algorithm for individual coefficients over Horner. Blue indicates a speedup. All cells use a batch of 32 paths and eight words per path.}
    \label{fig:word_speedup}
\end{figure}

\begin{figure}[htbp]
    \centering
    \includegraphics[width=0.94\linewidth]{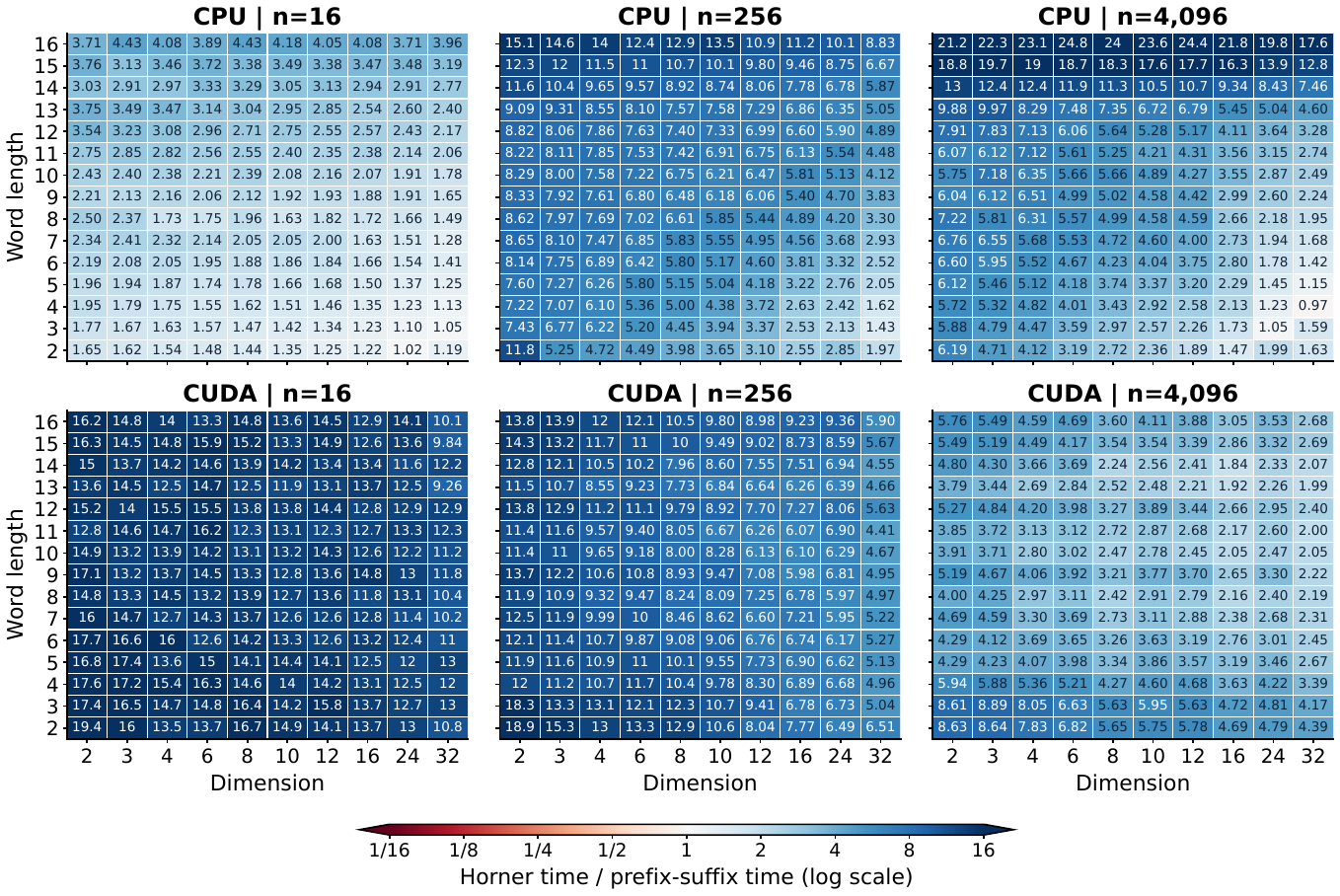}
    \caption{Speedup of the backward prefix-suffix algorithm for individual coefficients over Horner. Blue indicates a speedup. All cells use a batch of 32 paths and eight words per path.}
    \label{fig:word_speedup_backward}
\end{figure}

Figures~\ref{fig:word_speedup} and~\ref{fig:word_speedup_backward} show the speedup of the prefix-suffix method for single coefficients over Horner's method on batches of $32$ paths with $n=16,256$ and $4096$ segments. For each dimension $d$ and word length $m$, we compute $8$ words. Tables~\ref{tab:word_speedup} and~\ref{tab:word_speedup_backward} summarise the results. On CPU, the forward median increases from $1.08$ at $n=16$ to $3.58$ at $n=4096$, and the backward pass wins in $449$ of $450$ measured parameter combinations. On CUDA, prefix-suffix wins for every tested input in both passes. At $n=256$, its median speedups are $19.69$ in the forward pass and $9.20$ in the backward pass. The corresponding medians at $n=4096$ are $3.00$ and $3.58$.

\begin{table}[htbp]
    \centering
    \small
    \setlength{\tabcolsep}{3pt}
    \begin{tabular}{l!{\vrule}rrrr!{\vrule}rrrr}
        \hline
        \multicolumn{1}{l!{\vrule}}{} & \multicolumn{4}{c!{\vrule}}{CPU} & \multicolumn{4}{c}{CUDA} \\
        $n$ & Wins/total & Median & Min & Max & Wins/total & Median & Min & Max \\
        \hline
        $16$ & $101/150$ & $1.08$ & $0.73$ & $1.38$ & $150/150$ & $17.10$ & $14.31$ & $22.32$ \\
        $256$ & $149/150$ & $2.89$ & $0.85$ & $4.55$ & $150/150$ & $19.69$ & $12.48$ & $26.92$ \\
        $4096$ & $150/150$ & $3.58$ & $1.58$ & $6.92$ & $150/150$ & $3.00$ & $1.29$ & $14.08$ \\
        \hline
    \end{tabular}
    \par\vspace{4pt}
    \caption{Single-precision forward speedups for individual coefficients. A win is a cell in Figure~\ref{fig:word_speedup} where prefix-suffix has a lower runtime than Horner. We report the fraction of winning cells and the median speed up and the minimum and maximum across measured cells.}
    \label{tab:word_speedup}
\end{table}

\begin{table}[htbp]
    \centering
    \small
    \setlength{\tabcolsep}{3pt}
    \begin{tabular}{l!{\vrule}rrrr!{\vrule}rrrr}
        \hline
        \multicolumn{1}{l!{\vrule}}{} & \multicolumn{4}{c!{\vrule}}{CPU} & \multicolumn{4}{c}{CUDA} \\
        $n$ & Wins/total & Median & Min & Max & Wins/total & Median & Min & Max \\
        \hline
        $16$ & $150/150$ & $2.12$ & $1.02$ & $4.43$ & $150/150$ & $13.69$ & $9.26$ & $19.44$ \\
        $256$ & $150/150$ & $6.76$ & $1.43$ & $15.05$ & $150/150$ & $9.20$ & $4.41$ & $18.88$ \\
        $4096$ & $149/150$ & $5.14$ & $0.97$ & $24.77$ & $150/150$ & $3.58$ & $1.84$ & $8.89$ \\
        \hline
    \end{tabular}
    \par\vspace{4pt}
    \caption{Single-precision backward speedups for individual coefficients. A win is a cell in Figure~\ref{fig:word_speedup_backward} where prefix-suffix has a lower runtime than Horner. We report the fraction of winning cells and the median speed up and the minimum and maximum across measured cells.}
    \label{tab:word_speedup_backward}
\end{table}

\FloatBarrier
\section{Conclusion}

We have presented a prefix-suffix factorisation for the computation of truncated signatures and individual signature coefficients. For full truncated signatures, the factorisation recovers high levels of the signature from lower signature levels of the prefixes and suffixes of the path. Collecting these factors into matrix products and applying a sub-cubic matrix multiplication routine gives an arithmetic bound of \(\mathcal{O}_d(nd^{(\omega-1)m/2})\) for both forward computation and backpropagation when \(d\) is fixed and \(n\geq d^{m/2}\). For \(2<\omega<3\), this improves asymptotically on Horner’s \(\mathcal{O}(nd^m)\) bound. Our CPU and GPU experiments demonstrate practical gains in both passes, with larger median speedups in backpropagation on both devices.\par\medskip

For individual coefficients, the prefix-suffix algorithm requires \(\tfrac12 nm^2+\mathcal{O}(nm)\) multiplications in the forward pass and \(\tfrac54 nm^2+\mathcal{O}(nm)\) in backpropagation. The corresponding counts for Horner’s algorithm are \(nm^2+\mathcal{O}(nm)\) and \(\tfrac72 nm^2+\mathcal{O}(nm)\). These reductions come at the cost of additional working memory. Our coefficient experiments show speedups on both CPU and GPU, with prefix-suffix faster in both passes for every tested CUDA configuration.\par

\clearpage
\appendix

\section{Construction of the Legendre factors}\label{app:legendre_factors}

The averages $P^\star$ and $Q^\star$ in Theorem~\ref{thm:legendre_factorisation} can be computed recursively from the path increments. For any word $w$, let
\begin{equation}
    P^\star_{r,i}(w):=\int_0^1\nu_r(u)p_i^w(u)\,du,\qquad
    Q^\star_{r,i}(w):=\int_0^1\nu_r(u)q_i^w(u)\,du.
\end{equation}
For $|w|=a-1-r$ and $|w|=b-r$ respectively, these are the coordinates of $P^\star_{r,i}$ and $Q^\star_{r,i}$ in \eqref{eq:legendre_averages}.

\begin{prop}[Legendre coefficient recurrences]\label{prop:word_legendre_recurrences}
    For a word $u$, a letter $c$ and $1\leq i\leq n$, the Legendre coefficients of orders $r\geq1$ satisfy
    \begin{align}
        \widehat p^{\mkern3mu uc}_{r,i}
        &=(v_i)_c\left(\frac{\widehat p^{\mkern3mu u}_{r-1,i}}{2(2r-1)}-\frac{\widehat p^{\mkern3mu u}_{r+1,i}}{2(2r+3)}\right),\label{eq:word_prefix_modes}\\
        \widehat q^{\mkern3mu cu}_{r,i}
        &=(v_i)_c\left(\frac{\widehat q^{\mkern3mu u}_{r+1,i}}{2(2r+3)}-\frac{\widehat q^{\mkern3mu u}_{r-1,i}}{2(2r-1)}\right),\label{eq:word_suffix_modes}
    \end{align}
    with constant coefficients
    \begin{equation}\label{eq:word_constant_coefficients}
        \widehat p^{\mkern3mu uc}_{0,i}=p_{i-1}^{uc}(1)+(v_i)_c\left(\frac{\widehat p^{\mkern3mu u}_{0,i}}2-\frac{\widehat p^{\mkern3mu u}_{1,i}}6\right),\qquad
        \widehat q^{\mkern3mu cu}_{0,i}=q_{i+1}^{cu}(0)+(v_i)_c\left(\frac{\widehat q^{\mkern3mu u}_{0,i}}2+\frac{\widehat q^{\mkern3mu u}_{1,i}}6\right)
    \end{equation}
    and endpoint updates
    \begin{equation}\label{eq:word_endpoint_updates}
        p_i^{uc}(1)=p_{i-1}^{uc}(1)+(v_i)_c\widehat p^{\mkern3mu u}_{0,i},\qquad
        q_i^{cu}(0)=q_{i+1}^{cu}(0)+(v_i)_c\widehat q^{\mkern3mu u}_{0,i},
    \end{equation}
    where we set $p_0^{uc}(1)=q_{n+1}^{cu}(0)=0$, $p_i^\emptyset=q_i^\emptyset=1$, and take coefficients above the degree of the polynomials to be zero.
\end{prop}
\begin{proof}
    Differentiating \eqref{eq:legendre_segment_polynomials} in the word coordinates $uc$ and $cu$ gives
    \begin{equation}\label{eq:p_q_deriv}
        (p_i^{uc})'(s)=(v_i)_c p_i^u(s),\qquad
        (q_i^{cu})'(s)=-(v_i)_c q_i^u(s).
    \end{equation}
    For $r\geq1$, $\ell_{r-1} - \ell_{r+1}$ is zero on the boundary since $\ell_{r+1}(0)=\ell_{r-1}(0)=(-1)^{r-1}$ and $\ell_{r+1}(1)=\ell_{r-1}(1)=1$. Using $\ell_{r+1}'-\ell_{r-1}'=2(2r+1)\ell_r$ in \eqref{eq:legendre_projection_coefficient} and integrating by parts gives
    \begin{equation}\label{eq:im_running_out_of_equation_names}
        \widehat f_r=\frac12\int_0^1 f'(s)\bigl(\ell_{r-1}(s)-\ell_{r+1}(s)\bigr)\,ds.
    \end{equation}
    For $j\in\{r-1,r+1\}$, \eqref{eq:legendre_projection_coefficient} gives
    \begin{equation}
        \int_0^1 p_i^u(s)\ell_j(s)\,ds=\frac{\widehat p^{\mkern3mu u}_{j,i}}{2j+1},\qquad
        \int_0^1 q_i^u(s)\ell_j(s)\,ds=\frac{\widehat q^{\mkern3mu u}_{j,i}}{2j+1}.
    \end{equation}
    Substituting $f=p_i^{uc}$ and $f=q_i^{cu}$ into \eqref{eq:im_running_out_of_equation_names} gives
    \begin{align*}
        \widehat p^{\mkern3mu uc}_{r,i}
        &=\frac{(v_i)_c}{2}\int_0^1 p_i^u(s)\bigl(\ell_{r-1}(s)-\ell_{r+1}(s)\bigr)\,ds
        =(v_i)_c\left(\frac{\widehat p^{\mkern3mu u}_{r-1,i}}{2(2r-1)}
        -\frac{\widehat p^{\mkern3mu u}_{r+1,i}}{2(2r+3)}\right),\\
        \widehat q^{\mkern3mu cu}_{r,i}
        &=-\frac{(v_i)_c}{2}\int_0^1 q_i^u(s)\bigl(\ell_{r-1}(s)-\ell_{r+1}(s)\bigr)\,ds
        =(v_i)_c\left(\frac{\widehat q^{\mkern3mu u}_{r+1,i}}{2(2r+3)}
        -\frac{\widehat q^{\mkern3mu u}_{r-1,i}}{2(2r-1)}\right),
    \end{align*}
    which shows \eqref{eq:word_prefix_modes} and \eqref{eq:word_suffix_modes}.\par\medskip

    By \eqref{eq:legendre_segment_polynomials}, $p_i^{uc}(0)=p_{i-1}^{uc}(1)$ for $i>1$ and $q_i^{cu}(1)=q_{i+1}^{cu}(0)$ for $i<n$. Integrating \eqref{eq:p_q_deriv} gives
    \begin{align*}
        p_i^{uc}(s)&=p_{i-1}^{uc}(1)+(v_i)_c\int_0^s p_i^u(t)\,dt,\\
        q_i^{cu}(s)&=q_{i+1}^{cu}(0)+(v_i)_c\int_s^1 q_i^u(t)\,dt.
    \end{align*}
    Evaluating at $s=1$ and $s=0$ respectively gives  \eqref{eq:word_endpoint_updates}. Integrating the two identities over $s$ gives
    \begin{align*}
        \widehat p^{\mkern3mu uc}_{0,i}-p_{i-1}^{uc}(1)
        &=(v_i)_c\int_0^1\int_0^s p_i^u(t)\,dt\,ds
        =(v_i)_c\int_0^1 (1-t) p_i^u(t)dt,\\
        \widehat q^{\mkern3mu cu}_{0,i}-q_{i+1}^{cu}(0)
        &=(v_i)_c\int_0^1\int_s^1 q_i^u(t)\,dt\,ds
        =(v_i)_c\int_0^1 t q_i^u(t)dt.
    \end{align*}
    Using $\ell_1(t)=2t-1$ and \eqref{eq:legendre_projection_coefficient} gives
    \begin{align*}
        \int_0^1 (1-t)p_i^u(t)\,dt
        &=\frac12\int_0^1 p_i^u(t)(1-\ell_1(t))\,dt
        =\frac{\widehat p^{\mkern3mu u}_{0,i}}2-\frac{\widehat p^{\mkern3mu u}_{1,i}}6,\\
        \int_0^1 t\,q_i^u(t)\,dt
        &=\frac12\int_0^1 q_i^u(t)(1+\ell_1(t))\,dt
        =\frac{\widehat q^{\mkern3mu u}_{0,i}}2+\frac{\widehat q^{\mkern3mu u}_{1,i}}6,
    \end{align*}
    which gives \eqref{eq:word_constant_coefficients}.
\end{proof}

\begin{prop}[Recurrences for the weighted averages]\label{prop:weighted_avg_recurrences}
    For $r\geq0$, $1\leq i\leq n$, words $w$ and letters $x,y$,
    \begin{align}
        P^\star_{r,i}(\emptyset)&=Q^\star_{r,i}(\emptyset)=1,\label{eq:moment_initial_empty}\\
        P^\star_{r,i}(x)&=P_{i-1}^{x}+\frac{(v_i)_x}{2},\label{eq:moment_initial_prefix}\\
        Q^\star_{r,i}(x)&=Q_i^{x}+\frac{(v_i)_x}{2},\label{eq:moment_initial_suffix}\\
        P^\star_{0,i}(wyx) &= \sum_{j<i}(v_j)_xP^\star_{0,j}(wy)+\frac{(v_i)_x}{2}P^\star_{0,i}(wy)-\frac{(v_i)_x(v_i)_y}{12}P^\star_{1,i}(w),\label{eq:legendre_mean}\\
        Q^\star_{0,i}(xyw) &= \sum_{j>i}(v_j)_xQ^\star_{0,j}(yw)+\frac{(v_i)_x}{2}Q^\star_{0,i}(yw)-\frac{(v_i)_x(v_i)_y}{12}Q^\star_{1,i}(w),\label{eq:legendre_suffix_mean}\\
        P^\star_{r,i}(wxy) &= P^\star_{r-1,i}(wxy)-\frac{(v_i)_x(v_i)_y}{4(2r+1)(2r+3)}P^\star_{r+1,i}(w), \qquad \text{for } r \geq 1,\label{eq:legendre_higher}\\
        Q^\star_{r,i}(xyw) &= Q^\star_{r-1,i}(xyw)-\frac{(v_i)_x(v_i)_y}{4(2r+1)(2r+3)}Q^\star_{r+1,i}(w), \qquad \text{for } r \geq 1.\label{eq:legendre_suffix_higher}
    \end{align}
\end{prop}

\begin{proof}
    Note that the weights $\nu_r$ integrate to one and are symmetric about $1/2$. Using $p_i^\emptyset(u) = q_i^\emptyset(u) = 1$, $p_i^x(u)=P_{i-1}^x+u(v_i)_x$ and $q_i^x(u)=Q_i^x+(1-u)(v_i)_x$ gives \eqref{eq:moment_initial_empty}--\eqref{eq:moment_initial_suffix}.

    For the prefix mean, integrating $(p_j^{wyx})'=(v_j)_x p_j^{wy}$ over the preceding segments and up to $u$ on segment $i$ gives
    \begin{equation}
        p_i^{wyx}(u)=\sum_{j<i}(v_j)_x\int_0^1p_j^{wy}(s)\,ds+(v_i)_x\int_0^u p_i^{wy}(s)\,ds.
    \end{equation}
    Integrating over $u$ and using \eqref{eq:legendre_projection_derivative} gives
    \begin{align}
        P^\star_{0,i}(wyx)&=\sum_{j<i}(v_j)_xP^\star_{0,j}(wy)+(v_i)_x\int_0^1(1-u)p_i^{wy}(u)\,du\\
        &=\sum_{j<i}(v_j)_xP^\star_{0,j}(wy)+\frac{1}{2}(v_i)_x\int_0^1(1-\ell_1(u))p_i^{wy}(u)\,du\\
        &= \sum_{j<i}(v_j)_xP^\star_{0,j}(wy)+\frac{(v_i)_x}{2}P^\star_{0,i}(wy)-\frac{(v_i)_x(v_i)_y}{12}P^\star_{1,i}(w),
    \end{align}
    which gives \eqref{eq:legendre_mean}. For the suffix, integrating $(q_j^{xyw})'=-(v_j)_xq_j^{yw}$ from segment $i$ to the end of the path gives
    \begin{equation}
        q_i^{xyw}(u)=\sum_{j>i}(v_j)_x\int_0^1q_j^{yw}(s)\,ds
        +(v_i)_x\int_u^1q_i^{yw}(s)\,ds.
    \end{equation}
    Integrating over $u$ and using \eqref{eq:legendre_projection_derivative} gives
    \begin{align}
        Q^\star_{0,i}(xyw)&=\sum_{j>i}(v_j)_xQ^\star_{0,j}(yw)+(v_i)_x\int_0^1u\,q_i^{yw}(u)\,du\\
        &=\sum_{j>i}(v_j)_xQ^\star_{0,j}(yw)+\frac{1}{2}(v_i)_x\int_0^1(1+\ell_1(u))q_i^{yw}(u)\,du\\
        &=\sum_{j>i}(v_j)_xQ^\star_{0,j}(yw)+\frac{(v_i)_x}{2}Q^\star_{0,i}(yw)-\frac{(v_i)_x(v_i)_y}{12}Q^\star_{1,i}(w),
    \end{align}
    which gives \eqref{eq:legendre_suffix_mean}. For $r\geq1$, direct differentiation of \eqref{eq:legendre_weights} gives
    \begin{equation}\label{eq:nu_second_deriv}
        \nu_{r+1}''=4(2r+1)(2r+3)(\nu_{r-1}-\nu_r).
    \end{equation}
    Note that both $\nu_{r+1}$ and $\nu_{r+1}'$ vanish at $u=0,1$. Integrating by parts twice therefore gives, for either $f=p_i^{wxy}$ or $f=q_i^{xyw}$,
    \begin{equation*}
        \int_0^1\nu_{r+1}''(u)f(u)\,du
        =\int_0^1\nu_{r+1}(u)f''(u)\,du.
    \end{equation*}
    Note that
    \begin{equation*}
        (p_i^{wxy})''=(v_i)_x(v_i)_y p_i^w,\qquad
        (q_i^{xyw})''=(v_i)_x(v_i)_y q_i^w.
    \end{equation*}
    Using \eqref{eq:nu_second_deriv} and integrating by parts twice gives
    \begin{align}
        P^\star_{r,i}(wxy)
        &=P^\star_{r-1,i}(wxy)-\frac{1}{4(2r+1)(2r+3)}\int_0^1\nu_{r+1}''(u)p_i^{wxy}(u)\,du\\
        &=P^\star_{r-1,i}(wxy)-\frac{1}{4(2r+1)(2r+3)}\int_0^1\nu_{r+1}(u)(p_i^{wxy})''(u)\,du\\
        &=P^\star_{r-1,i}(wxy)-\frac{(v_i)_x(v_i)_y}{4(2r+1)(2r+3)}P^\star_{r+1,i}(w),
    \end{align}
    which gives \eqref{eq:legendre_higher}. Similarly,
    \begin{align}
        Q^\star_{r,i}(xyw)
        &=Q^\star_{r-1,i}(xyw)-\frac{1}{4(2r+1)(2r+3)}\int_0^1\nu_{r+1}''(u)q_i^{xyw}(u)\,du\\
        &=Q^\star_{r-1,i}(xyw)-\frac{1}{4(2r+1)(2r+3)}\int_0^1\nu_{r+1}(u)(q_i^{xyw})''(u)\,du\\
        &=Q^\star_{r-1,i}(xyw)-\frac{(v_i)_x(v_i)_y}{4(2r+1)(2r+3)}Q^\star_{r+1,i}(w),
    \end{align}
    which gives \eqref{eq:legendre_suffix_higher}.
\end{proof}

\FloatBarrier
\section{Double-precision runtime results}\label{app:float64}

\begin{figure}[htbp]
    \centering
    \includegraphics[width=0.94\linewidth,trim=0 0 0 16pt,clip]{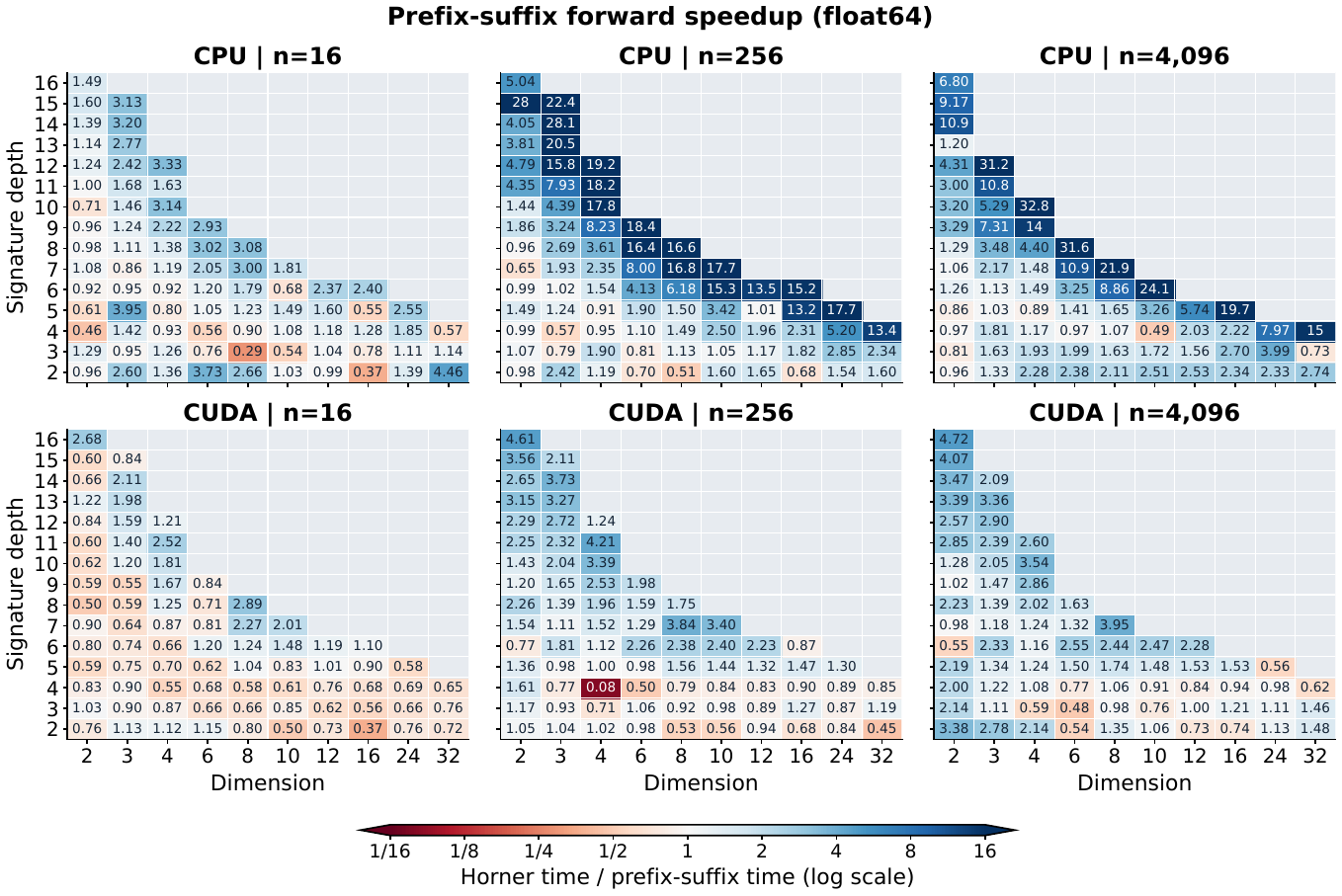}
    \caption{Double-precision speedup of the prefix-suffix algorithm over Horner. Blue indicates a speedup. All cells use a batch of 32 paths.}
    \label{fig:float64_ps_forward_speedup}
\end{figure}

\begin{figure}[htbp]
    \centering
    \includegraphics[width=0.94\linewidth,trim=0 0 0 16pt,clip]{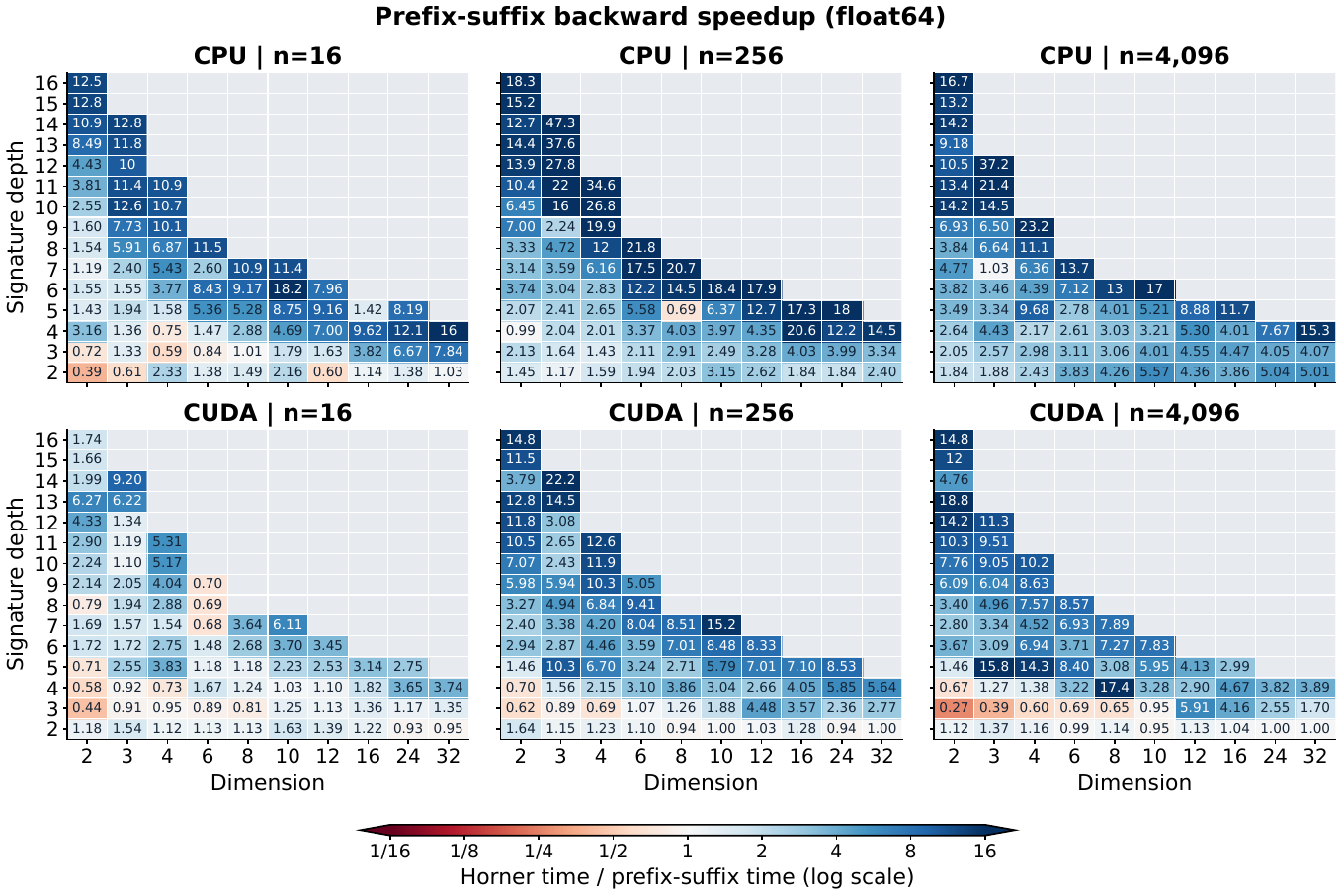}
    \caption{Double-precision speedup of the backward prefix-suffix algorithm over Horner. Blue indicates a speedup. All cells use a batch of 32 paths.}
    \label{fig:float64_ps_backward_speedup}
\end{figure}

We repeat the experiments of Section~\ref{sec:runtime_results} in double precision on the same CPU and GPU. Figures~\ref{fig:float64_ps_forward_speedup} and~\ref{fig:float64_ps_backward_speedup} show the forward and backward speedups for truncated signatures. Tables~\ref{tab:float64_truncated_forward} and~\ref{tab:float64_truncated_backward} summarise the results over the measured cells.

\begin{table}[htbp]
    \centering
    \small
    \setlength{\tabcolsep}{3pt}
    \begin{tabular}{l!{\vrule}rrrr!{\vrule}rrrr}
        \hline
        \multicolumn{1}{l!{\vrule}}{} & \multicolumn{4}{c!{\vrule}}{CPU} & \multicolumn{4}{c}{CUDA} \\
        $n$ & Wins/total & Median & Min & Max & Wins/total & Median & Min & Max \\
        \hline
        $16$ & $54/78$ & $1.24$ & $0.29$ & $4.46$ & $26/78$ & $0.81$ & $0.37$ & $2.89$ \\
        $256$ & $65/78$ & $2.35$ & $0.51$ & $28.11$ & $51/78$ & $1.29$ & $0.08$ & $4.61$ \\
        $4096$ & $59/67$ & $2.33$ & $0.49$ & $32.85$ & $55/72$ & $1.47$ & $0.48$ & $4.72$ \\
        \hline
    \end{tabular}
    \par\vspace{4pt}
    \caption{Double-precision forward speedups for truncated signatures. A win is a cell in Figure~\ref{fig:float64_ps_forward_speedup} where prefix-suffix has a lower runtime than Horner. We report the fraction of winning cells and the median speed up and the minimum and maximum across measured cells.}
    \label{tab:float64_truncated_forward}
\end{table}

\begin{table}[htbp]
    \centering
    \small
    \setlength{\tabcolsep}{3pt}
    \begin{tabular}{l!{\vrule}rrrr!{\vrule}rrrr}
        \hline
        \multicolumn{1}{l!{\vrule}}{} & \multicolumn{4}{c!{\vrule}}{CPU} & \multicolumn{4}{c}{CUDA} \\
        $n$ & Wins/total & Median & Min & Max & Wins/total & Median & Min & Max \\
        \hline
        $16$ & $66/73$ & $3.82$ & $0.39$ & $18.16$ & $59/74$ & $1.55$ & $0.44$ & $9.20$ \\
        $256$ & $70/72$ & $4.03$ & $0.69$ & $47.28$ & $66/74$ & $3.69$ & $0.62$ & $22.24$ \\
        $4096$ & $64/64$ & $4.51$ & $1.03$ & $37.22$ & $56/67$ & $3.82$ & $0.27$ & $18.80$ \\
        \hline
    \end{tabular}
    \par\vspace{4pt}
    \caption{Double-precision backward speedups for truncated signatures. A win is a cell in Figure~\ref{fig:float64_ps_backward_speedup} where prefix-suffix has a lower runtime than Horner. We report the fraction of winning cells and the median speed up and the minimum and maximum across measured cells.}
    \label{tab:float64_truncated_backward}
\end{table}

\FloatBarrier

\begin{figure}[htbp]
    \centering
    \includegraphics[width=0.94\linewidth,trim=0 0 0 16pt,clip]{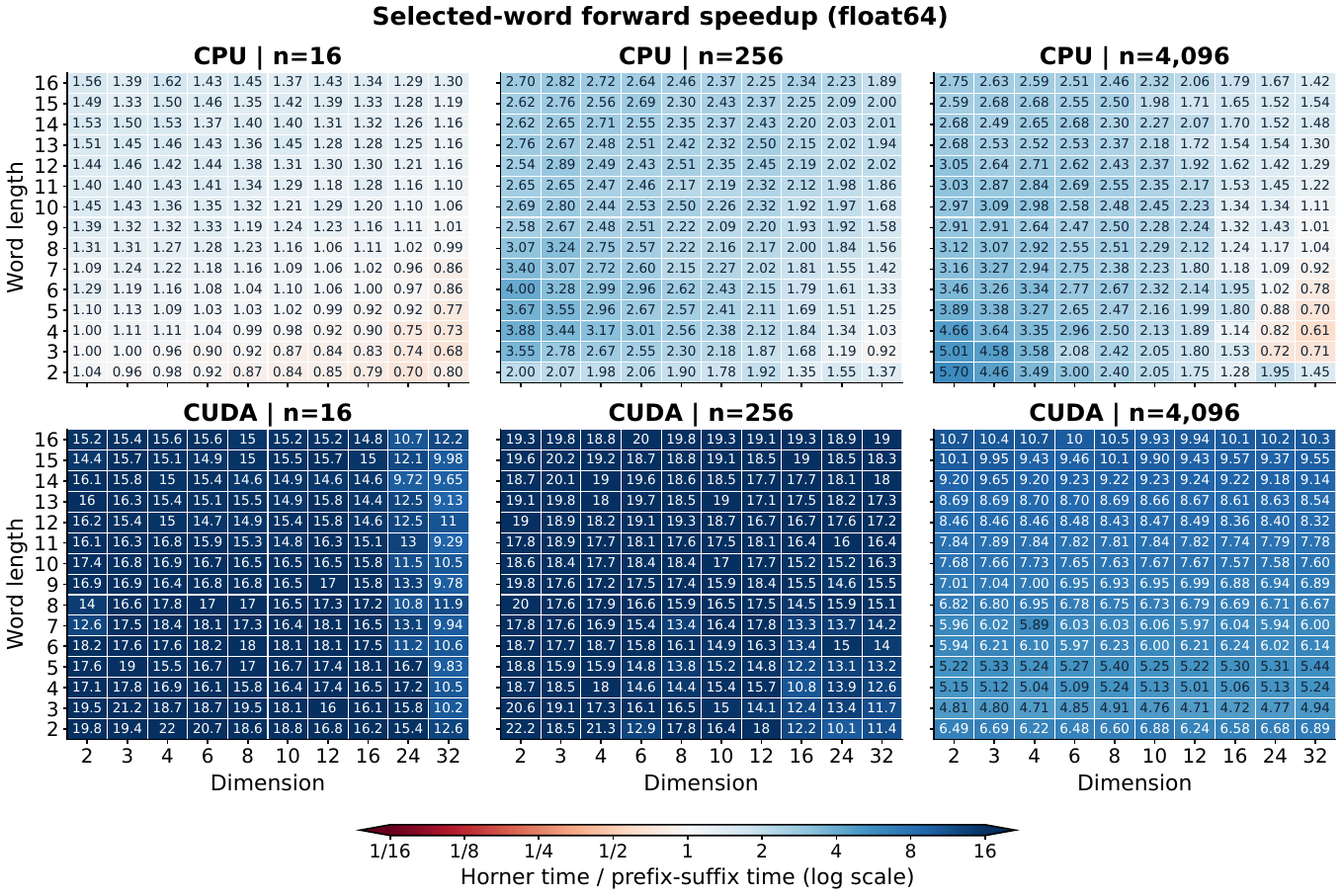}
    \caption{Double-precision speedup of the prefix-suffix algorithm for individual coefficients over Horner. Blue indicates a speedup. All cells use a batch of 32 paths and eight words per path.}
    \label{fig:float64_word_speedup}
\end{figure}

\begin{figure}[htbp]
    \centering
    \includegraphics[width=0.94\linewidth,trim=0 0 0 16pt,clip]{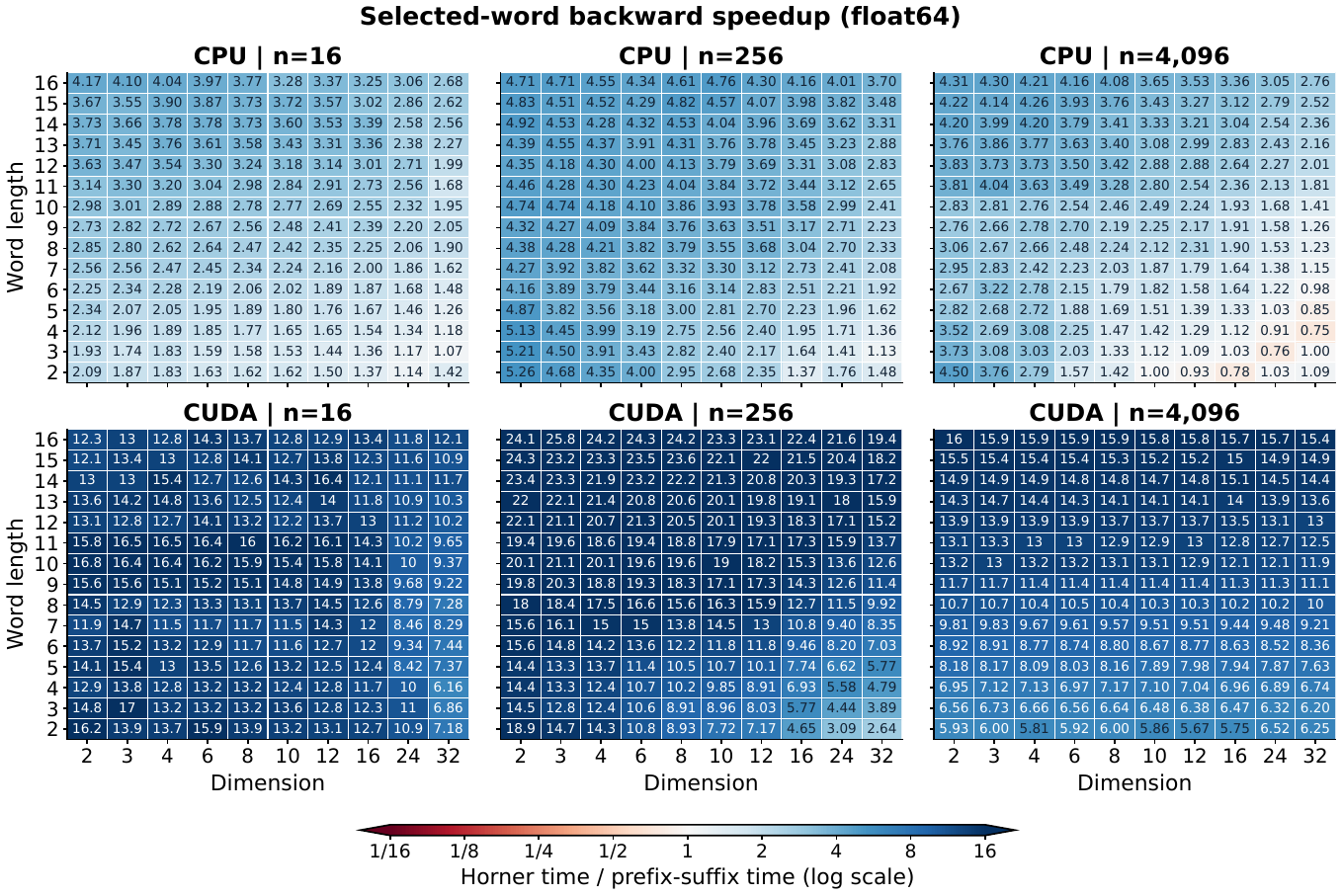}
    \caption{Double-precision speedup of the backward prefix-suffix algorithm for individual coefficients over Horner. Blue indicates a speedup. All cells use a batch of 32 paths and eight words per path.}
    \label{fig:float64_word_speedup_backward}
\end{figure}

Figures~\ref{fig:float64_word_speedup} and~\ref{fig:float64_word_speedup_backward} repeat the eight-word experiments in double precision. Tables~\ref{tab:float64_word_speedup} and~\ref{tab:float64_word_speedup_backward} summarise the results. Prefix-suffix wins in every CUDA cell. At $n=4096$, the CUDA backward median is $11.40$ in double precision and $3.58$ in single precision. On CPU, the double-precision backward pass wins in all cells at $n=16$ and $256$, and in $142$ of $150$ cells at $n=4096$.

\begin{table}[htbp]
    \centering
    \small
    \setlength{\tabcolsep}{3pt}
    \begin{tabular}{l!{\vrule}rrrr!{\vrule}rrrr}
        \hline
        \multicolumn{1}{l!{\vrule}}{} & \multicolumn{4}{c!{\vrule}}{CPU} & \multicolumn{4}{c}{CUDA} \\
        $n$ & Wins/total & Median & Min & Max & Wins/total & Median & Min & Max \\
        \hline
        $16$ & $116/150$ & $1.19$ & $0.68$ & $1.62$ & $150/150$ & $15.97$ & $9.13$ & $22.00$ \\
        $256$ & $149/150$ & $2.34$ & $0.92$ & $4.00$ & $150/150$ & $17.62$ & $10.15$ & $22.18$ \\
        $4096$ & $142/150$ & $2.36$ & $0.61$ & $5.70$ & $150/150$ & $6.95$ & $4.71$ & $10.74$ \\
        \hline
    \end{tabular}
    \par\vspace{4pt}
    \caption{Double-precision forward speedups for individual coefficients. A win is a cell in Figure~\ref{fig:float64_word_speedup} where prefix-suffix has a lower runtime than Horner. We report the fraction of winning cells and the median speed up and the minimum and maximum across measured cells.}
    \label{tab:float64_word_speedup}
\end{table}

\begin{table}[htbp]
    \centering
    \small
    \setlength{\tabcolsep}{3pt}
    \begin{tabular}{l!{\vrule}rrrr!{\vrule}rrrr}
        \hline
        \multicolumn{1}{l!{\vrule}}{} & \multicolumn{4}{c!{\vrule}}{CPU} & \multicolumn{4}{c}{CUDA} \\
        $n$ & Wins/total & Median & Min & Max & Wins/total & Median & Min & Max \\
        \hline
        $16$ & $150/150$ & $2.51$ & $1.07$ & $4.17$ & $150/150$ & $13.00$ & $6.16$ & $17.02$ \\
        $256$ & $150/150$ & $3.78$ & $1.13$ & $5.26$ & $150/150$ & $16.45$ & $2.64$ & $25.80$ \\
        $4096$ & $142/150$ & $2.65$ & $0.75$ & $4.50$ & $150/150$ & $11.40$ & $5.67$ & $15.96$ \\
        \hline
    \end{tabular}
    \par\vspace{4pt}
    \caption{Double-precision backward speedups for individual coefficients. A win is a cell in Figure~\ref{fig:float64_word_speedup_backward} where prefix-suffix has a lower runtime than Horner. We report the fraction of winning cells and the median speed up and the minimum and maximum across measured cells.}
    \label{tab:float64_word_speedup_backward}
\end{table}

\FloatBarrier

\section{Complexity}\label{app:complexity_proofs}

We provide counts of the scalar arithmetic operations required when our algorithms are executed serially. Memory bounds count working storage only and exclude input and output storage. We note that our cost estimate for rectangular matrix multiplication \eqref{eq:rectangular_block_estimate} typically dominates the cost of other operations in the algorithm. For a product of an $M\times K$ and a $K\times N$ matrix, let $q=\min\{M,K,N\}$ and $\gamma=3-\omega$ as in \eqref{eq:rectangular_block_estimate}. Since $q^\gamma\leq q$, we have
\begin{equation}\label{eq:rectangular_block_bounds}
    \max\{MK,KN,MN\}\leq \frac{MKN}{q^\gamma},\qquad q^2\leq MN.
\end{equation}
Thus work which is linear in the number of entries of the matrices is covered by the product estimate.

\subsection{Horner's algorithm}\label{app:horner_complexity}

\begin{prop}[Complexity of Horner's algorithm for truncated signatures]\label{prop:horner_signature_complexity}
    Let $n\geq1$, $d\geq2$ and $m\geq1$. Let $v_1,\ldots,v_n\in\mathbb{R}^d$ and suppose $\mathcal{L}$ is a differentiable scalar function of $S^{\leq m}$. The truncated signature and the derivatives $\partial\mathcal{L}/\partial v_i$ can each be computed using $\mathcal{O}(nd^m)$ arithmetic operations and $\mathcal{O}(d^m)$ working memory using Horner's algorithm.
\end{prop}

\begin{proof}
    The complexities for the forward computation are given in~\cite[Appendix~A.1]{kidger2021signatory}. Consider the backward computation. Given $S_i$ one can recover $S_{i-1}$ by applying Horner's method to the update $S_{i-1}=S_i\otimes\exp(-v_i)$~\cite[Appendix~C]{kidger2021signatory}. Each such update costs $\mathcal{O}(d^m)$ operations. One must then recompute the forward update from $S_{i-1}$ to $S_i$, and reverse it to propagate the adjoints of $S_i$ to $S_{i-1}$ and $v_i$.\par\medskip

    For $k\geq2$, write $S_i^{k,r}$ for the intermediate tensors in the Horner update \eqref{eq:horner_update}, so that
    \begin{equation}
        S_i^{k,1}=S_{i-1}^1+\frac{v_i}{k}, \qquad S_i^{k,r}=S_{i-1}^r+\frac{S_i^{k,r-1}\otimes v_i}{k-r+1} \quad (2\leq r\leq k), \qquad S_i^{k,k}=S_i^k.
    \end{equation}
    For a multi-index $J$ of length $r-1$ and $a\in\{1,\ldots,d\}$, the adjoint updates for $r=k,\ldots,2$ are
    \begin{align}
        (\bar S_{i-1}^r)_{Ja} &\mathrel{+}=(\bar S_i^{k,r})_{Ja},\\
        (\bar S_i^{k,r-1})_J &\mathrel{+}=\frac{1}{k-r+1}\sum_{a=1}^d(\bar S_i^{k,r})_{Ja}(v_i)_a,\\
        (\bar v_i)_a &\mathrel{+}=\frac{1}{k-r+1}\sum_J(\bar S_i^{k,r})_{Ja}(S_i^{k,r-1})_J.
    \end{align}
    For $r=1$, the updates are $\bar S_{i-1}^1\mathrel{+}=\bar S_i^{k,1}$ and $\bar v_i\mathrel{+}=\bar S_i^{k,1}/k$. The update of $S_i^1=S_{i-1}^1+v_i$ is reversed in the same way. These updates require a constant number of operations per component of $S_i^{k,r}$. Thus both recomputation and backpropagation cost $\mathcal{O}(d^m)$ operations and require $\mathcal{O}(d^m)$ working memory. The complete backward computation therefore uses $\mathcal{O}(nd^m)$ operations and $\mathcal{O}(d^m)$ working memory.
\end{proof}

\begin{prop}[Complexity of Horner's algorithm for a single coefficient]\label{prop:horner_coefficient_complexity}
    Let $n\geq1$, $d\geq1$ and $m\geq2$, and let $I\in\{1,\ldots,d\}^m$. The coefficient $S^I$ can be computed using Horner's algorithm with $\mathcal{O}(nm^2)$ arithmetic operations and $\mathcal{O}(m)$ working memory. Each segment update uses $m(m-1)$ multiplications and $m(m+1)/2$ additions.
\end{prop}

\begin{proof}
In \eqref{eq:horner_coef}, the update for $j=1$ uses one addition. For $j\geq2$, the update is
\begin{align}
    h_1^{(j)} &= S_{i-1}^{I_1}+\frac{(v_i)_{i_1}}{j},\\
    h_r^{(j)} &= S_{i-1}^{I_r}+\frac{(v_i)_{i_r}}{j-r+1}h_{r-1}^{(j)} \quad (2\leq r<j),\\
    S_i^{I_j} &= S_{i-1}^{I_j}+(v_i)_{i_j}h_{j-1}^{(j)},
\end{align}
requiring $\sum_{j=2}^m\bigl(1+2(j-2)+1\bigr)=m(m-1)$ multiplications and $\sum_{j=1}^m j=\frac{1}{2}m(m+1)$ additions. The prefix coefficients and the intermediate values for one $j$ use $\mathcal{O}(m)$ working memory, which can be reused between updates.
\end{proof}

\begin{prop}[Complexity of the backward Horner algorithm for a coefficient]\label{prop:horner_coefficient_backprop_complexity}
    Let $n\geq1$, $d\geq1$ and $m\geq2$. Let $v_1,\ldots,v_n\in\mathbb{R}^d$ and $I=(i_1,\ldots,i_m)\in\{1,\ldots,d\}^m$. Suppose $\mathcal{L}$ is a differentiable scalar function of $S^I$ and $\bar S^I=\partial\mathcal{L}/\partial S^I$. Given $S^J_i$ for all prefixes $J$ of $I$, the derivatives $\bar v_i=\partial\mathcal{L}/\partial v_i$ can be computed using $\mathcal{O}(nm^2)$ arithmetic operations and $\mathcal{O}(m)$ working memory. Each backward update by a segment uses $\frac{7}{2}m(m-1)-m+1$ multiplications and $2m^2$ additions.
\end{prop}

\begin{proof}
Given $S_i^J$ for all prefixes $J$ of $I$, one can recover the prefixes $S_{i-1}^J$ by applying \eqref{eq:horner_coef} with the increment $-v_i$. The per-segment cost is given by Proposition~\ref{prop:horner_coefficient_complexity}. For each $j=2,\ldots,m$, recompute the intermediate values using
\begin{equation}
    h_1^{(j)}=S_{i-1}^{I_1}+\frac{(v_i)_{i_1}}{j}, \qquad h_r^{(j)}=S_{i-1}^{I_r}+\frac{(v_i)_{i_r}}{j-r+1}h_{r-1}^{(j)} \quad (2\leq r<j),
\end{equation}
retaining these values and the scaled factors $(v_i)_{i_r}/(j-r+1)$. This costs $\sum_{j=2}^m(2j-3)=(m-1)^2$ multiplications and $\sum_{j=2}^m(j-1)=\frac{1}{2}m(m-1)$ additions.\par\medskip

Reverse these computations in increasing order of $j$. For $j\geq2$, reversing the final update gives
\begin{equation}
    \bar S_{i-1}^{I_j}\gets\bar S_i^{I_j}, \qquad \bar h_{j-1}^{(j)}\gets(v_i)_{i_j}\bar S_i^{I_j}, \qquad (\bar v_i)_{i_j}\mathrel{+}=h_{j-1}^{(j)}\bar S_i^{I_j}.
\end{equation}
For $r=j-1,\ldots,2$, reversing the intermediate updates gives
\begin{align}
    \bar S_{i-1}^{I_r} &\mathrel{+}=\bar h_r^{(j)},\\
    \bar h_{r-1}^{(j)} &\gets\frac{(v_i)_{i_r}}{j-r+1}\bar h_r^{(j)}, \qquad (\bar v_i)_{i_r}\mathrel{+}=\frac{h_{r-1}^{(j)}}{j-r+1}\bar h_r^{(j)}.
\end{align}
Finally, reversing $h_1^{(j)}$ gives $\bar S_{i-1}^{I_1}\mathrel{+}=\bar h_1^{(j)}$ and $(\bar v_i)_{i_1}\mathrel{+}=\bar h_1^{(j)}/j$. The total per-segment cost of reconstructing the prefixes and backpropagating the adjoints is therefore
\begin{equation}
    m(m-1)+(m-1)^2+\frac{3m(m-1)}{2} = \frac{7m(m-1)}{2}-m+1 \quad\text{multiplications},
\end{equation}
\begin{equation}
    \frac{m(m+1)}{2}+\frac{m(m-1)}{2}+m(m-1)+m = 2m^2 \quad\text{additions}
\end{equation}
requiring $\mathcal{O}(m)$ working memory.
\end{proof}

\subsection{The prefix-suffix algorithm}\label{app:prefix_suffix_complexity}

\begin{lemma}\label{lem:balanced_level_sum}
    Let $d\geq2$, $0\leq\gamma\leq1$, $0\leq m_0<m$ and $Q,c>0$. For each $k=m_0+1,\ldots,m$, let $q_k>0$ satisfy $q_k\geq Q/(c\,d^{\lceil(m-k)/2\rceil})$. Then
    \begin{equation*}
        \sum_{k=m_0+1}^{m}\frac{d^k}{q_k^\gamma}\leq \frac{4c^\gamma d^m}{Q^\gamma}.
    \end{equation*}
\end{lemma}
\begin{proof}
    We have for $j=m-k$,
    \begin{equation*}
        \frac{c^\gamma d^m}{Q^\gamma}\sum_{j=0}^{m-m_0-1}d^{-j+\gamma\lceil j/2\rceil}
        \leq \frac{c^\gamma d^m}{Q^\gamma}\sum_{j=0}^\infty d^{-\lfloor j/2\rfloor}
        =\frac{2c^\gamma d^m}{Q^\gamma(1-1/d)} \leq 4c^\gamma d^m/Q^\gamma,
    \end{equation*}
    since $d \geq 2$.
\end{proof}

\begin{proof}[Proof of Theorem~\ref{thm:horner_prefix_suffix_complexity}]
    Fix $m_0<k\leq m$. The factors $L$ and $R$ have dimensions $d^{a_k}\times na_k$ and $na_k\times d^{b_k}$. By \eqref{eq:rectangular_block_estimate}, multiplying them requires
    \begin{equation}\label{eq:product_bound}
        \mathcal{O}\!\left(\frac{na_k d^k}{q_k^{3-\omega}}\right),\qquad q_k=\min\{d^{b_k},na_k\}
    \end{equation}
    operations. For each increment, computing its tensor powers through degree $a_k$ requires $\mathcal{O}(d^{a_k})$ operations. Each column of $L$ then requires $\mathcal{O}(d^{a_k})$ operations, and the Horner recurrence in Algorithm~\ref{alg:horner_prefix_suffix} requires $\mathcal{O}(d^{b_k})$ operations per row of $R$. Thus factor construction is linear in the number of factor entries and is bounded by the complexity of the matrix product by \eqref{eq:rectangular_block_bounds}. By \eqref{eq:preparation_depths}, $m_P=m_Q=m_0$. Hence the prefix and suffix updates require $\mathcal{O}(nd^{m_0})$ operations by Proposition~\ref{prop:horner_signature_complexity} and $\mathcal{O}(nd^{m_0})$ memory. Again, these operations are bounded by the complexity bound of the matrix product.\par\medskip

    Let $Q=\min\{d^{m_0},nm\}$. Since $a_k\geq m/4$ and $m_0-b_k\leq\lceil(m-k)/2\rceil$, we have
    \begin{equation*}
        q_k\geq \frac{Q}{4d^{\lceil(m-k)/2\rceil}}.
    \end{equation*}
    By Lemma~\ref{lem:balanced_level_sum}, summing \eqref{eq:product_bound} over $k=m_0+1,\ldots,m$ and using $a_k\leq m$ gives
    \begin{equation*}
        n\sum_{k=m_0+1}^m\frac{a_kd^k}{q_k^{3-\omega}}
        \leq nm\sum_{k=m_0+1}^m\frac{d^k}{q_k^{3-\omega}}
        \leq \frac{4\cdot4^{3-\omega}nm d^m}{Q^{3-\omega}},
    \end{equation*}
    This gives \eqref{eq:signature_complexity}. Reusing the factor buffers between levels requires $\mathcal{O}(nm d^{\lceil m/2\rceil})$ memory, which also covers prefix and suffix storage. The intermediate product has $d^k$ entries, and the block matrix multiplication uses $\mathcal{O}(q_k^2)$ memory, with $q_k^2\leq d^k$ by \eqref{eq:rectangular_block_bounds}. This gives the stated memory bound.
\end{proof}

\subsection{Compact Legendre form of the prefix-suffix algorithm}\label{app:legendre_complexity}

\begin{proof}[Proof of Theorem~\ref{thm:legendre_complexity} and Proposition~\ref{prop:legendre_backward_complexity}]
    Fix a level $k>m_0$. Let $C_r=\binom{d+2r}{2r+1}$ be the number of multisets of size $2r+1$ over the set $\{1,\ldots,d\}$. The factors in \eqref{eq:legendre_factors} have dimensions $M_r\times n$ and $n\times N_r$, where
    \begin{equation}
        M_r=d^{a_k-1-r}C_r,\qquad N_r=d^{b_k-r}.
    \end{equation}
    Since $C_r\geq d$, $a_k\leq b_k$ and $r\leq a_k-1$, both $M_r$ and $N_r$ are at least $d^{a_k-r}\geq d$. With $q_r=\min\{n,M_r,N_r\}$ and $\gamma=3-\omega$, \eqref{eq:rectangular_block_estimate} gives a cost of $\mathcal{O}(nM_rN_r/q_r^\gamma)$ per product. This also bounds each adjoint product in \eqref{eq:matrix_backprop}, since the sizes of those matrix products are permutations of the dimensions above.\par\medskip

    To construct the factors, compute the weighted prefix averages $P^\star_{r,i}(w)$ for $r+|w|\leq a_k-1$ and the weighted suffix averages $Q^\star_{r,i}(w)$ for $r+|w|\leq b_k$, for $1\leq i\leq n$, in increasing word length $|w|$ and increasing $r$, using Proposition \ref{prop:weighted_avg_recurrences}. For the $r=0$, \eqref{eq:legendre_mean} and \eqref{eq:legendre_suffix_mean} use the prefix and suffix sums
    \begin{equation*}
        \sum_{j<i}(v_j)_xP^\star_{0,j}(wy),\qquad
        \sum_{j>i}(v_j)_xQ^\star_{0,j}(yw).
    \end{equation*}
    The remaining terms for the $r=0$ recurrences and the higher-order recurrences \eqref{eq:legendre_higher} and \eqref{eq:legendre_suffix_higher} require constant work per segment and average. For $t=a_k-1$ or $t=b_k$, the number of averages per segment is
    \begin{equation}
        \sum_{s=0}^t(t-s+1)d^s=d^t\sum_{j=0}^t(j+1)d^{-j}\leq4d^t.
    \end{equation}
    Thus the weighted averages take $\mathcal{O}(n(d^{a_k-1}+d^{b_k}))$ operations and storage to construct, uniformly for $d\geq2$. This work is bounded by the complexity of the matrix product for $r=0$ by \eqref{eq:rectangular_block_bounds}, since $M_0=d^{a_k}$ and $N_0=d^{b_k}$. A similar argument gives the same complexity and memory bounds for the backwards pass, where we recompute the factors and reverse the weighted-average recurrences in decreasing word length and order $r$.\par\medskip

    For each segment, initialise $v_i^{\{x\}}=(v_i)_x$ and compute the odd-degree monomials of degree at least three recursively by
    \begin{equation*}
        v_i^\mu=(v_i)_x(v_i)_y v_i^{\mu\setminus\{x,y\}},
    \end{equation*}
    where $x,y$ are occurrences in $\mu$. Computing these monomials and constructing $L_r,R_r$ costs $\mathcal{O}(n(M_r+N_r))$ per order, since $C_r\leq M_r$. Scaling the product and applying $\mathcal P_r$ costs $\mathcal{O}(M_rN_r)$. The corresponding reverse operations have the same costs, including $\mathcal P_r^\top$. These costs are bounded by the matrix multiplication cost estimate using \eqref{eq:rectangular_block_bounds}. The total number of entries in the product satisfies
    \begin{equation}
        \sum_r M_rN_r
        \leq d^k\sum_{j=0}^\infty\binom{d+j-1}{j}d^{-j}
        =d^k(1-1/d)^{-d}
        \leq e^2d^k.
    \end{equation}
    Since $q_r\geq\min\{n,d\}$, summing the product costs over $r$ and $k$ gives \eqref{eq:legendre_complexity_uniform}. For fixed $d$, set $q_0=\min\{n,d^{a_k}\}$. Since $q_r\geq q_0/d^r$ and $C_r=\mathcal{O}_d((r+1)^{d-1})$,
    \begin{equation}
        \sum_r\frac{nM_rN_r}{q_r^\gamma}
        \leq\frac{nd^k}{q_0^\gamma}\sum_{r=0}^\infty\frac{C_r}{d^{1+(\omega-1)r}}
        =\mathcal{O}_d\!\left(\frac{nd^k}{q_0^\gamma}\right).
    \end{equation}
    With $Q=\min\{n,d^{\lfloor m/2\rfloor}\}$, we have $q_0\geq Q/d^{\lceil(m-k)/2\rceil}$. Lemma~\ref{lem:balanced_level_sum} with $c=1$ gives
    \begin{equation*}
        n\sum_{k=m_0+1}^m\frac{d^k}{q_0^\gamma}\leq\frac{4nd^m}{Q^\gamma},
    \end{equation*}
    where $q_0$ depends on $k$. This gives \eqref{eq:legendre_complexity}. At level $k$, the factors, averages, monomials and their adjoints use $\mathcal{O}(n\sum_r(M_r+N_r))$ memory. The products use $\mathcal{O}(\sum_r M_rN_r)$ memory by \eqref{eq:rectangular_block_bounds}. For fixed $d$, $\sum_r M_r=\mathcal{O}_d(d^{a_k})$ and $\sum_r N_r=\mathcal{O}(d^{b_k})$. Reusing memory between levels gives $\mathcal{O}_d(nd^{m/2}+d^m)$ working memory.
\end{proof}

\subsection{Multiplication counts for single coefficients}\label{app:word_factor_count}

\begin{proof}[Proof of Theorem~\ref{thm:word_forward_complexity}]
For $r\geq0$, precompute $\sigma_r=(2r)!/r!$ and store the rescaled Legendre coefficients $\sigma_r\widehat p^{\mkern3mu u}_{r,i}$ and $\sigma_r\widehat q^{\mkern3mu u}_{r,i}$. By \eqref{eq:word_prefix_modes} and \eqref{eq:word_suffix_modes}, adjoining a letter $c$ gives, for $r\geq1$,
\begin{equation}\label{eq:rescaled_word_coefficient_recurrences}
\begin{aligned}
    \sigma_r\widehat p^{\mkern3mu uc}_{r,i}
    &=(v_i)_c\left(\sigma_{r-1}\widehat p^{\mkern3mu u}_{r-1,i}
    -\frac{\sigma_{r+1}\widehat p^{\mkern3mu u}_{r+1,i}}{(4r+2)(4r+6)}\right),\\
    \sigma_r\widehat q^{\mkern3mu cu}_{r,i}
    &=(v_i)_c\left(\frac{\sigma_{r+1}\widehat q^{\mkern3mu u}_{r+1,i}}{(4r+2)(4r+6)}
    -\sigma_{r-1}\widehat q^{\mkern3mu u}_{r-1,i}\right).
\end{aligned}
\end{equation}
The constant coefficients and endpoints follow from \eqref{eq:word_constant_coefficients} and \eqref{eq:word_endpoint_updates}. For a word of length $j\geq2$, the updates of orders $r=1,\ldots,j-2$ require $2(j-2)$ multiplications per segment, with the denominators precomputed. The constant coefficient, endpoint and remaining updates and the pairing in \eqref{eq:word_pairing} require $\mathcal{O}(nm)$ multiplications in total. Since the split is balanced and $|w|+|z|=m-1$, the forward count is
\begin{equation}\label{eq:word_interior_updates}
    2n\left(\sum_{j=2}^{|w|}(j-2)+\sum_{j=2}^{|z|}(j-2)\right)+\mathcal{O}(nm)
    =\tfrac12nm^2+\mathcal{O}(nm).
\end{equation}
The prefix and suffix computations each retain a constant number of rows of at most $m$ coefficients per segment, requiring $\mathcal{O}(nm)$ working memory.
\end{proof}

\begin{proof}[Proof of Theorem~\ref{thm:word_backward_complexity}]
Recompute and store the rescaled Legendre coefficients $\sigma_r\widehat p^{\mkern3mu u}_{r,i}$ for prefixes $u$ of $w$ and $\sigma_r\widehat q^{\mkern3mu u}_{r,i}$ for suffixes $u$ of $z$, together with their endpoints. Reverse the recurrences starting with \eqref{eq:word_pairing}. For each update in \eqref{eq:rescaled_word_coefficient_recurrences} of order $r=1,\ldots,j-2$, the recomputation uses two multiplications and reversal uses three. The remaining updates require $\mathcal{O}(nm)$ multiplications, so the backward count is
\begin{equation}
    5n\left(\sum_{j=2}^{|w|}(j-2)+\sum_{j=2}^{|z|}(j-2)\right)+\mathcal{O}(nm)
    =\tfrac54 nm^2+\mathcal{O}(nm)
\end{equation}
multiplications. The saved forward values and their adjoints require $\mathcal{O}(nm^2)$ working memory.
\end{proof}

\section{Factorisation into multiple matrices}\label{sec:multiple_factors}

\begin{prop}[Matrix factorisation with multiple factors]\label{prop:multiple_factors}
    Let $n\geq1$ and $r\geq2$, let $a_1,\ldots,a_{r-1}\geq1$ and $a_r\geq0$ be integers, and set $k=a_1+\cdots+a_r$. For integers $\ell,\alpha\geq0$ and $1\leq i\leq j\leq n$, define
    \begin{equation}\label{eq:weighted_interval}
        W_{\ell,\alpha}(i,j):=\sum_{\substack{c_i+\cdots+c_j=\ell\\c_i,\ldots,c_j\geq0}}\frac{v_i^{\otimes c_i}\otimes\cdots\otimes v_j^{\otimes c_j}}{(c_i+\alpha)!c_{i+1}! \cdots c_j!}.
    \end{equation}
    For $1\leq h<r$, set $q_h:=a_1+\cdots+a_h$, $\mathcal{I}_h:=\{1,\ldots,n\}\times\{1,\ldots,q_h\}$ and $D_h:=nq_h$, and order $\mathcal{I}_h$ lexicographically. Define $A_1\in\mathbb{R}^{d^{a_1}\times D_1}$ by
    \begin{equation}\label{eq:multiple_matrix_first}
        (A_1)_{:,(i,\beta)}:=\operatorname{vec}_{a_1}\!\left(P_{i-1}^{a_1-\beta}\otimes v_i^{\otimes\beta}\right), \qquad (i,\beta)\in\mathcal{I}_1.
    \end{equation}
    For $2\leq h<r$, define $A_h\in\mathbb{R}^{D_{h-1}d^{a_h}\times D_h}$ by
    \begin{equation}\label{eq:multiple_matrix_middle}
        (A_h)_{((i,\alpha),:),(j,\beta)}:=\begin{cases}\operatorname{vec}_{a_h}(v_i^{\otimes a_h}), & j=i,\ \beta=\alpha+a_h,\\\operatorname{vec}_{a_h}\!\left(W_{a_h-\beta,\alpha}(i,j-1)\otimes v_j^{\otimes\beta}\right), & j>i,\ 1\leq\beta\leq a_h,\\0, & \text{otherwise},\end{cases}
    \end{equation}
    where $(i,\alpha)\in\mathcal{I}_{h-1}$, $(j,\beta)\in\mathcal{I}_h$. Define $A_r\in\mathbb{R}^{D_{r-1}\times d^{a_r}}$ by
    \begin{equation}\label{eq:multiple_matrix_last}
        (A_r)_{(i,\alpha),:}:=\operatorname{vec}_{a_r}\!\left(\sum_{\ell=0}^{a_r}\frac{v_i^{\otimes\ell}\otimes Q_i^{a_r-\ell}}{(\alpha+\ell)!}\right)^\top, \qquad (i,\alpha)\in\mathcal{I}_{r-1}.
    \end{equation}
    Let $p(h):=\sum_{j=h+1}^{r-1}a_j$ for $1\leq h<r$. Then
    \begin{equation}\label{eq:multiple_matrix_factorisation}
        \operatorname{Mat}_{k-a_r,a_r}(S^k)=\left[\prod_{h=1}^{r-1}\left(A_h\boxtimes\operatorname{Id}_{d^{p(h)}}\right)\right]A_r,
    \end{equation}
    where $\operatorname{Id}_N$ denotes the $N \times N$ identity matrix and $\boxtimes$ denotes the Kronecker product.
\end{prop}

\begin{proof}
    By Chen's identity, grouping the terms of \eqref{eq:weighted_interval} by the number $\ell$ of copies of $v_i$ gives
    \begin{equation*}
        W_{b,\alpha}(i,n)=\sum_{\ell=0}^b\frac{v_i^{\otimes\ell}\otimes Q_i^{b-\ell}}{(\alpha+\ell)!}.
    \end{equation*}
    Taking $a=a_1$ and $b=k-a_1$ in the tensor expansion \eqref{eq:prefix_suffix_integral_expansion} in the proof of Theorem~\ref{thm:main} gives
    \begin{equation*}
        S^k=\sum_{i=1}^n\sum_{\alpha=1}^{a_1}
        P_{i-1}^{a_1-\alpha}\otimes v_i^{\otimes\alpha}\otimes W_{k-a_1,\alpha}(i,n).
    \end{equation*}
    The first $a_1$ tensor factors give the columns of $A_1$ in \eqref{eq:multiple_matrix_first}. For $a\geq1$ and $b\geq0$, group the terms of $W_{a+b,\alpha}(i,n)$ by the segment $j$ containing the $a$-th tensor factor. If $j=i$, then $c_i\geq a$. If $j>i$, write $\beta=a-\sum_{t=i}^{j-1}c_t$, so that the first $a$ factors contain $\beta$ copies of $v_j$. It follows from \eqref{eq:weighted_interval} that
    \begin{align}
        W_{a+b,\alpha}(i,n)
        &=v_i^{\otimes a}\otimes W_{b,\alpha+a}(i,n)\notag\\
        &\quad+\sum_{j=i+1}^n\sum_{\beta=1}^a W_{a-\beta,\alpha}(i,j-1)\otimes v_j^{\otimes\beta}\otimes W_{b,\beta}(j,n).\label{eq:weighted_interval_split}
    \end{align}
    Applying \eqref{eq:weighted_interval_split} with $a=a_h$ and $b=k-q_h$ for $h=2,\ldots,r-1$ gives the middle blocks in \eqref{eq:multiple_matrix_middle}. The remaining tensor $W_{a_r,\alpha}(i,n)$ gives row $(i,\alpha)$ of $A_r$ in \eqref{eq:multiple_matrix_last}. Flattening at $k-a_r$ gives \eqref{eq:multiple_matrix_factorisation}, with each $\operatorname{Id}_{d^{p(h)}}$ acting on the next $p(h)$ tensor factors.
\end{proof}

\begin{remark}
    For $r=2$, the matrices $A_1$ and $A_2$ are exactly $L$ and $R$ from Theorem~\ref{thm:main}.
\end{remark}

\begin{prop}\label{prop:multiple_factor_cost}
    Under the assumptions of Proposition~\ref{prop:multiple_factors}, let $d\geq2$ and suppose Assumption~\ref{ass:matrix_multiplication} holds. The upper bound obtained by applying \eqref{eq:rectangular_block_estimate} to each product in a dense left-to-right evaluation of \eqref{eq:multiple_matrix_factorisation} is no smaller asymptotically than the bound for the two-factor method with split $(k-a_r,a_r)$.
\end{prop}
\begin{proof}
    Write $a=k-a_r$ and $b=a_r$. Since $p(1)=a-a_1$ and $q_{r-1}=a$, the last product in a left-to-right evaluation has dimensions
    \begin{equation*}
        (d^a\times na)(na\times d^b).
    \end{equation*}
    These are the dimensions of $L$ and $R$ in Theorem~\ref{thm:main}. Thus the estimate for the multiple-factor method includes the same matrix multiplication bound \eqref{eq:rectangular_block_estimate} as the two-factor method.\par\medskip

    For the two-factor method, preparing the prefixes and suffixes costs $\mathcal{O}(n(d^{a-1}+d^b))$ by Proposition~\ref{prop:horner_signature_complexity}. Forming the $na$ columns of $L$ and rows of $R$ costs $\mathcal{O}(na(d^a+d^b))$. Both costs are bounded by the matrix multiplication complexity by \eqref{eq:rectangular_block_bounds}, which gives the result.
\end{proof}

\bibliographystyle{alpha}
\bibliography{references}

\end{document}